\documentclass[10pt,a4paper]{article}
\let\originalss\ss

\usepackage{graphicx,latexsym,euscript,makeidx,color,bm}
\usepackage{amsmath,amsfonts,amssymb,amsthm,thmtools,mathtools,mathrsfs,enumerate}
\usepackage{longtable}
\usepackage{hyperref}
\hypersetup{colorlinks=true,linkcolor=blue,citecolor=red}

\usepackage{geometry}
\allowdisplaybreaks[4]
\renewcommand*{\arraystretch}{1.1}

\def\dbE{\mathbb{E}}     
\def\dbF{\mathbb{F}}

\def\dbR{\mathbb{R}}   
\def\dbS{\mathbb{S}}

\def\ss{\smallskip}             \def\hb{\hbox}
\def\ms{\medskip}

\def\q{\quad}                \def\tr{\mathop{\hb{\rm tr}}\nolimits}
\def\qq{\qquad}             
\def\no{\noindent}          
         
\def\nn{\nonumber}         
\def\rf{\eqref}

\def\3n{\negthinspace \negthinspace \negthinspace }
\def\2n{\negthinspace \negthinspace }
\def\1n{\negthinspace }
\def\bel{\begin{equation}\label}
\def\ee{\end{equation}}
\def\bea{\begin{eqnarray}}
\def\eea{\end{eqnarray}}
\def\bt{\begin{theorem}\label}
\def\et{\end{theorem}}
\def\bc{\begin{corollary}\label}
\def\ec{\end{corollary}}
\def\bex{\begin{example}\label}
\def\ex{\end{example}}
\def\bl{\begin{lemma}\label}
\def\el{\end{lemma}}
\def\bp{\begin{proposition}\label}
\def\ep{\end{proposition}}
\def\br{\begin{remark}\label}
\def\er{\end{remark}}
\def\ba{\begin{array}}
\def\ea{\end{array}}
\def\bde{\begin{definition}\label}
\def\ede{\end{definition}}

\newtheoremstyle{thry}
{}
{}
{\sl}
{}
{\bf}
{.}
{.5em}
{}
\theoremstyle{thry}

\newtheorem{theorem}{Theorem}[section]

\newtheorem{proposition}[theorem]{Proposition}
\newtheorem{corollary}[theorem]{Corollary}
\newtheorem{lemma}[theorem]{Lemma}

\theoremstyle{definition}
\newtheorem{definition}[theorem]{Definition}
\newtheorem{example}[theorem]{Example}

\theoremstyle{remark}
\newtheorem{remark}[theorem]{Remark}

\def\punct{}
\newtheoremstyle{dotless}{}{}{\rm}{}{\bf}{\punct}{.5em}{}
\theoremstyle{dotless}

\newtheorem{taggedassumptionx}{}
\newenvironment{taggedassumption}[1]
 {\renewcommand\thetaggedassumptionx{#1}\taggedassumptionx}
 {\endtaggedassumptionx}

\makeatletter

   \@addtoreset{equation}{section}

   \newcommand{\setword}[2]{%
   \phantomsection
   #1\def\@currentlabel{\unexpanded{#1}}\label{#2}%
   }
\makeatother

\newcommand{\R}{\dbR}
\newcommand{\Sn}{\dbS^n}
\newcommand{\Sp}{\dbS_+^n}
\newcommand{\Spp}{\dbS_{++}^n}

\newcommand{\spec}{\sigma}
\newcommand{\E}{\dbE}
\newcommand{\F}{\dbF} 

\DeclareRobustCommand{\authorcontact}[2]{%
  \fontfamily{ptm}\selectfont\frenchspacing
  #1~(\href{mailto:#2}{\textcolor{black}{#2}}).%
}

\begin{document}

\title{\bf Infinite-Horizon Time-Inconsistent Stochastic Linear-Quadratic Optimal Control Problems}

\author{
Yutao Chen\thanks{\authorcontact{School of Mathematical Sciences, Fudan University, Shanghai 200433, China}{ytchen22@m.fudan.edu.cn}}
~~~
Zhaoqing Li\thanks{\authorcontact{School of Mathematical Sciences, Shenzhen University, Shenzhen 518060, China}{lizhaoqing2024@mails.szu.edu.cn}}
~~~
Hanxiao Wang\thanks{\authorcontact{Corresponding author. School of Mathematical Sciences, Shenzhen University, Shenzhen 518060, China}{hxwang@szu.edu.cn}}
}

\date{\today}

\maketitle

\vskip-0.5cm

\no{\bf Abstract.}
We study closed-loop equilibria in the class of time-invariant linear
feedback strategies for infinite-horizon stochastic linear-quadratic
control problems with constant coefficients and nonexponential discounting.
We assume that the uncontrolled system is mean-square exponentially stable,
the running cost is positive definite, and the discounting function $w$ is
positive, nonincreasing, and continuously differentiable with $w(0)=1$.
Under these assumptions, we reduce the existence of such equilibria
to the solvability of a nonlinear algebra integral equation (AIE, for short).
The proof of existence relies on truncation of the AIE,
Brouwer's fixed point theorem, an a priori matrix bound, and a uniform
estimate for the spectral abscissa of the associated Lyapunov operator.
We show that the AIE admits a positive definite solution
whenever the integral of $w$ exceeds a constant $\tau$ determined by
the system and the cost matrices. In this case, the closed-loop system
is mean-square exponentially stable.
For each integrable discounting function whose instantaneous discount rate
tends to zero, we construct a two-dimensional deterministic system
for which the AIE has no solution.
In particular, for the power discounting function $w(t)=(1+t)^{-p}$ with $p>0$,
the AIE is solvable for all systems and cost matrices
satisfying the basic assumptions if and only if $0<p\le1$.

\ms
\no{\bf Keywords.}
time-inconsistent,
stochastic linear-quadratic control, infinite horizon, closed-loop equilibrium,
algebra integral equation.

\ms
\no{\bf AMS 2020 Mathematics Subject Classification.} 93E20, 49N10, 49N35, 47H10.

\ms

\section{Introduction}

Let $W$ be a standard one-dimensional $\F$-Brownian motion defined on
a complete filtered probability space $(\Omega,\mathcal F,\F,\mathbb P)$
satisfying the usual conditions, where $\F=\{\mathcal F_s\}_{s\ge0}$.
Denote the expectation with respect to $\mathbb P$ by $\E$. For each positive
integer $k$, let $\mathbb S^k_+$ denote the cone of $k\times k$ real symmetric
positive semidefinite matrices. Let $n$ and $m$ be positive integers, and let
$
A,C\in\R^{n\times n},\, B,D\in\R^{n\times m},\,
Q\in\Sn_+,\, R\in\mathbb S^m_+,\, S\in\R^{n\times m}
$
be given constant matrices. Let $w:[0,\infty)\to(0,\infty)$ be a
continuously differentiable, nonincreasing function with $w(0)=1$.

\medskip

We consider the nonlinear algebra integral equation (AIE, for short)
\begin{equation}\label{eq:main}
	P=
	\E\int_0^\infty
	w(r)\Phi_P(r)^T
	\bigl(Q+S\Psi(P)+\Psi(P)^TS^T+\Psi(P)^T R\Psi(P)\bigr)
	\Phi_P(r)\,dr,
\end{equation}
where $P\in\Sn$ is the unknown symmetric matrix. For $P\in\Sn$ such that
$R+D^T PD$ is invertible, we define
\begin{equation}\label{eq:feedback}
	\Psi(P)=-
	\bigl(R+D^T PD\bigr)^{-1}
	\bigl(B^T P+D^T PC+S^T\bigr),
\end{equation}
and let $\Phi_P$ denote the fundamental solution matrix satisfying
\begin{equation}\label{eq:intro-fundamental}
	\left\{
	\begin{aligned}
		d\Phi_P(r)
		&=[A+B\Psi(P)]\Phi_P(r)\,dr
		+[C+D\Psi(P)]\Phi_P(r)\,dW(r),\\
		\Phi_P(0)&=I_n.
	\end{aligned}
	\right.
\end{equation}
We call the symmetric matrix $P$ a \emph{solution} of \eqref{eq:main},
if  $R+D^T PD$ is invertible,
the matrix integral on the right-hand side converges absolutely,
and $P$ satisfies the equation.


Equation \eqref{eq:main} arises from the following stochastic LQ control
problem. For any initial pair $(t,x)\in[0,\infty)\times\R^n$, consider the
controlled system
\begin{equation}\label{state}
\left\{
\begin{aligned}
dX(s)&=[AX(s)+Bu(s)]\,ds+[CX(s)+Du(s)]\,dW(s),
\qquad s\ge t,\\
 X(t)&=x,
\end{aligned}\right.
\end{equation}
and the weighted cost functional
\begin{equation}\label{eq:intro-cost}
	J(t,x;u)
	=
	\E\int_t^\infty
	w(s-t)
	\bigl[X(s)^T QX(s)+2X(s)^T Su(s)+u(s)^T Ru(s)\bigr]\,ds.
\end{equation}
Here $Q$ and $R$ are the state and control weighting matrices, respectively,
and $S$ is the coefficient matrix of the cross term between the state
and the control.

For a nonexponential discounting function $w$,
the problem is time inconsistent in general,
which means a control that is optimal at the initial time need not
remain optimal when the problem is reconsidered later.
Following Strotz's idea of consistent planning~\cite{Strotz1955},
we study equilibrium strategies.
In the present problem, the system coefficients are independent of
time and the discount weight depends only on the time difference $s-t$.
It is therefore natural to seek a time-invariant linear closed-loop
equilibrium strategy $\Theta\in\R^{m\times n}$, with the corresponding
control given by $u(s)=\Theta X(s)$.
Suppose that the uncontrolled system $(A,C)$ is $L^2$-stable (as defined in Section~\ref{subsec:notation}) and that the running cost
satisfies
\[
\begin{pmatrix}x\\u\end{pmatrix}^{T}
\begin{pmatrix}Q&S\\S^T&R\end{pmatrix}
\begin{pmatrix}x\\u\end{pmatrix}
=x^TQx+2x^TSu+u^TRu>0,\qquad (x,u)\ne(0,0).
\]
Under the above basic assumptions
(see \ref{ass:stability}--\ref{ass:discount} in Section~\ref{subsec:problem}),
Theorem~\ref{thm:verification} establishes a one-to-one correspondence
between such equilibrium strategies and the solutions of \eqref{eq:main}.
Each solution $P$ yields an equilibrium feedback matrix $\Psi(P)$.
Conversely, each such equilibrium strategy determines a solution
of the equation.
Thus, our main concern is the solvability of \eqref{eq:main}.

Time-inconsistent LQ problems have been studied over a finite horizon
in both the open-loop and the closed-loop formulations.
Hu, Jin, and Zhou~\cite{HuJinZhou2012,HuJinZhou2017} characterize
open-loop equilibria in terms of a flow of forward--backward stochastic
differential equations. For mean-field LQ problems, Yong~\cite{Yong2017}
constructs a closed-loop equilibrium strategy by means of a multi-person
differential game, and Wang~\cite{Wang2020} gives a characterization of
such strategies. Dou and L\"u~\cite{DouLu2020} extend Yong's approach
to stochastic evolution equations. In the deterministic case, Cai, Chen,
Peng, and Wei~\cite{CaiChenPengWei2022} study the corresponding equilibrium
Riccati equation. Li et al.~\cite{LiLiWangWu2026} consider a stochastic
LQ problem with an indefinite cost functional. For forward--backward stochastic
LQ problems, L\"u and Ma~\cite{LuMa2024} and L\"u, Ma, and
Wang~\cite{LuMaWang2026} use a priori estimates to study the existence
of equilibrium strategies.

When $w\equiv1$, the problem \eqref{state}--\eqref{eq:intro-cost} reduces to the
classical infinite-horizon stochastic LQ problem. In this case, the
optimal feedback matrix is independent of time and can be determined
from a stabilizing solution of the algebraic Riccati equation
(see Sun and Yong~\cite{SunYong2018}).
For indefinite stochastic LQ problems, Ait Rami and
Zhou~\cite{AitRamiZhou2000} study the relation between linear matrix
inequalities and Riccati equations. Yao, Zhang, and Zhou~\cite{YaoZhangZhou2001}
use semidefinite programming, and N.~Li et al.~\cite{LiLiPengXu2022}
develop a reinforcement learning method.
For infinite-horizon problems with mean-field terms or random coefficients,
see Huang, Li, and Yong~\cite{HuangLiYong2015} and Wei and Yu~\cite{WeiYu2021},
respectively. L\"u~\cite{Lu2024} studies infinite-horizon LQ problems for
stochastic evolution equations.

In the classical problem, the monotonicity of the value function is
often used to pass from a finite horizon to an infinite horizon.
Indeed, since the running cost is nonnegative, restricting a control
to a shorter interval does not increase the cost, provided that the
terminal cost is zero. Taking the infimum over all controls, we see
that the value for each fixed initial state is nondecreasing in the
length of the horizon. For a nonexponential discounting function $w$, however,
an equilibrium strategy need not minimize the cost functional.
The corresponding cost matrices need not have the above monotonicity
property. Thus, it is difficult to obtain an equilibrium strategy for
\eqref{state}--\eqref{eq:intro-cost} directly by letting the terminal
time tend to infinity.

Another difficulty concerns the stability of the closed-loop system.
In the classical problem, the $L^2$-stability of the optimal closed-loop
system follows from optimality whenever \eqref{state} is $L^2$-stabilizable.
For an equilibrium strategy, however, the stability of the closed-loop
system has to be established separately. Since the time horizon is infinite,
it is natural to seek an equilibrium strategy among the stabilizing
feedback matrices.
In the sub-infinite horizon problem studied by Chen, Lou, and
Wang~\cite{ChenLouWang2026}, the matrix integral over $[0,T]$ is finite
for any constant feedback matrix.
They establish the solvability of a delayed backward Riccati equation
by means of an a priori estimate and the Leray--Schauder fixed point theorem.
In our case, however, the nonlinear map on the right-hand side of
\eqref{eq:main} is defined only for those matrices $P$ for which
$R+D^T PD$ is invertible and the matrix integral is absolutely convergent.
The domain of this map is generally not a linear space.
An a priori bound on $P$ alone does not ensure the convergence of the
integral and is therefore insufficient for a direct application
of a fixed point theorem.

\ms

Our main results can be summarized as follows.

\textbf{(i) Existence of equilibria.}
Let $\tau>0$ be the constant defined in \eqref{eq:tau}, which depends
only on the system coefficients and the cost matrices.
Under \ref{ass:stability}--\ref{ass:discount}, we show that if
\[
\int_0^\infty w(r)\,dr>\tau,
\]
then the AIE \eqref{eq:main} admits a positive definite solution, and
the closed-loop system associated with every solution is mean-square
exponentially stable (Theorem~\ref{thm:existence}).
In particular, the above condition holds whenever $w$ is nonintegrable
(Corollary~\ref{cor:nonintegrable}).

\textbf{(ii) Exponentially weighted discounting functions.}
Under \ref{ass:stability}--\ref{ass:cost}, we further consider
discounting functions of the form
\[
w(r)=e^{-\beta r}\alpha(r),\qquad \beta\ge0,
\]
where $\alpha$ satisfies \ref{ass:discount}.
By an exponential change of variables, we show that \eqref{eq:main}
admits a positive definite solution if
\[
\int_0^\infty\alpha(r)\,dr>\tau_\beta,
\]
where $\tau_\beta$ is obtained from \eqref{eq:tau} by replacing $A$
with $A-\beta I_n/2$ (Corollary~\ref{thm:exponent}).
In particular, this condition holds whenever $\alpha$ is nonintegrable,
although $w$ is integrable when $\beta>0$.

\textbf{(iii) Nonexistence of equilibria.}
For each integrable discounting function $w$ satisfying \ref{ass:discount} and
\[
-\frac{w'(r)}{w(r)}\longrightarrow0
\quad\text{as }r\to\infty,
\]
we construct a two-dimensional deterministic LQ control problem
satisfying \ref{ass:stability}--\ref{ass:cost} for which \eqref{eq:main}
has no solution (Proposition~\ref{prop:integrable-counterexample}).

For the power discounting function $w(r)=(1+r)^{-p}$ with $p>0$,
Corollary~\ref{cor:nonintegrable} and
Proposition~\ref{prop:integrable-counterexample} show that $p=1$ is
the critical exponent. When $0<p\le1$, equation \eqref{eq:main} admits
a solution for all system and cost matrices satisfying
\ref{ass:stability}--\ref{ass:cost}. For every $p>1$, however, there
exist system and cost matrices satisfying \ref{ass:stability}--\ref{ass:cost}
for which \eqref{eq:main} has no solution.

\ms
The remainder of the paper is organized as follows.
Section~\ref{sec:preliminary} introduces the notation, formulates the
problem, and gives a characterization of equilibrium strategies.
It also presents some properties of stochastic Lyapunov operators
and the exponential change of variables.
Section~\ref{sec:solvability} states the main results.
Section~\ref{sec:proof} gives the proof of the existence theorem.
Section~\ref{sec:conclusion} concludes the main results.
The proofs of the equilibrium characterization and the counterexample
are given in Appendices~\ref{app:verification} and
\ref{app:counterexample}, respectively.

\section{Preliminaries}\label{sec:preliminary}

\subsection{Notation and basic definitions}\label{subsec:notation}

For a positive integer $k$, let $\mathbb S^k$ be the space of real symmetric
$k\times k$ matrices, and let $\mathbb S_+^k$ and $\mathbb S_{++}^k$
be its cones of positive semidefinite and positive definite matrices,
respectively.
For $X,Y\in\mathbb S^k$, write
\[
X\ge Y\iff X-Y\in\mathbb S_+^k,
\qquad
X>Y\iff X-Y\in\mathbb S_{++}^k.
\]
The transpose of a matrix or vector $M$ is denoted by $M^T$, and the trace
of a square matrix $X$ by $\tr X$.
For $X,Y\in\mathbb S^k$, define the trace inner product by
$
\langle X,Y\rangle:=\tr(XY).
$
We denote by $|\cdot|$ the Euclidean norm of a vector and by $\|\cdot\|$
the matrix norm induced by the Euclidean norm.
For linear operators on matrix spaces, we use the operator norm induced
by this matrix norm.
Let $I_k$ denote the $k\times k$ identity matrix. When the subscript is
omitted, $I$ denotes the identity matrix or identity operator on the space
indicated by the context.

The smallest and largest eigenvalues of a symmetric matrix $X$ are denoted
by $\lambda_{\min}(X)$ and $\lambda_{\max}(X)$, respectively.
For a linear operator $\mathcal A$ on a finite-dimensional vector space,
let $\spec(\mathcal A)$ denote its spectrum. All spectra are taken over $\mathbb C$.
The spectral radius of $\mathcal A$ is denoted by
\[
r(\mathcal A):=\max_{z\in\spec(\mathcal A)}|z|.
\]
The real and imaginary parts of a complex number $z$ are denoted by
$\operatorname{Re}z$ and $\operatorname{Im}z$, respectively.

Recall that $\F=\{\mathcal F_s\}_{s\ge0}$ is the filtration, $W$ is the
Brownian motion, and $\E$ denotes expectation under $\mathbb P$.
To define admissible controls and describe perturbations of a control
over a short time interval, we introduce the following spaces of processes.
Let $H$ be a Euclidean space and let $0\le t<T\le\infty$.
All processes in the following definitions are $H$-valued and
$\F$-progressively measurable. Set
\begin{align*}
L^2_{\F}(t,T;H)
&:=\Big\{\varphi:\E\int_t^T|\varphi(s)|^2\,ds<\infty\Big\},\\
L^2_{\F,\mathrm{loc}}(t,\infty;H)
&:=\Big\{\varphi:\E\int_t^T|\varphi(s)|^2\,ds<\infty
\text{ for every finite }T>t\Big\},\\
L^2_{\F,\beta}(t,\infty;H)
&:=\Big\{\varphi\in L^2_{\F,\mathrm{loc}}(t,\infty;H):
\E\int_t^\infty e^{-\beta(s-t)}|\varphi(s)|^2\,ds<\infty
\Big\}.
\end{align*}

For $F,G\in\R^{n\times n}$, let $\Phi_{F,G}$ denote the fundamental
solution matrix satisfying the following matrix-valued stochastic
differential equation
\begin{equation}\label{eq:fundamental}
	\left\{
	\begin{aligned}
		d\Phi_{F,G}(r)
		&=F\Phi_{F,G}(r)\,dr+G\Phi_{F,G}(r)\,dW(r),\\
		\Phi_{F,G}(0)&=I_n.
	\end{aligned}
	\right.
\end{equation}
Throughout, $(F,G)$ denotes the homogeneous linear stochastic system
with drift matrix $F$ and diffusion matrix $G$.
Thus, $\Phi_{F,G}(r)x$ is the solution at time $r$ of the system
$(F,G)$ with initial state $x$.

\begin{definition}
The system $(F,G)$ is said to be \emph{$L^2$-stable} if
\begin{equation}\label{eq:l2-stability-definition}
	\E\int_0^\infty|\Phi_{F,G}(r)x|^2\,dr<\infty,
	\qquad x\in\R^n.
\end{equation}
It is said to be \emph{mean-square exponentially stable} if there exist
constants $c,\omega>0$ such that
\begin{equation}\label{eq:ms-stability-definition}
	\E|\Phi_{F,G}(r)x|^2\le ce^{-\omega r}|x|^2,
	\qquad r\ge0,\quad x\in\R^n.
\end{equation}
\end{definition}

For finite-dimensional linear stochastic systems with constant coefficients,
$L^2$-stability and mean-square exponential stability are equivalent.
See \cite[Proposition~3.6]{HuangLiYong2015}.

For ease of reference, the following table lists the main notation
used in this paper and indicates where each symbol is defined.

\begingroup
\small
\renewcommand{\arraystretch}{1.15}
\begin{longtable}{@{}p{0.24\textwidth}p{0.70\textwidth}@{}}
	\hline
	Notation & Meaning and reference \\
	\hline
	\endfirsthead
	\hline
	Notation & Meaning and reference \\
	\hline
	\endhead
	\hline
	\endfoot
	
	$\bar Q$ & The matrix $Q-SR^{-1}S^T$ (see Assumption~\ref{ass:cost}). \\
	
	$Q_K$ & Running cost matrix under the feedback control $u=KX$
	(see \eqref{def:feedbackQ}). \\
	
	$\Psi(P)$ & Feedback matrix (see \eqref{eq:feedback}). \\
	
	$\Phi_\Theta$ & Fundamental solution matrix of the closed-loop system
	$(A+B\Theta,C+D\Theta)$. \\
	
	$\Phi_P$ & Fundamental solution matrix of the closed-loop system
	$(A+B\Psi(P),C+D\Psi(P))$ (see \eqref{eq:intro-fundamental}). \\
	
	$\mathcal U_w(t,x)$ & Set of admissible controls for the discounting
	function $w$ (see \eqref{eq:admissible-controls}). \\
	
	$\Sigma_\Theta(r)$ & Matrix representing the expected cost incurred
	from time $t+r$ onward under the feedback $u=\Theta X$, as evaluated
	at time $t$ (see \eqref{eq:continuation-matrix}). \\
	
	$\mathscr T_{F,G}(r)$ & Operator at time $r$ in the semigroup generated
	by $\mathcal L_{F,G}$ (see \eqref{eq:positive-semigroup}). \\
	
	$\mathcal L_{F,G}$ & Stochastic Lyapunov operator
	(see \eqref{eq:lyapunov-operator}). \\
	
	$\mathcal L_{F,G}^*$ & Adjoint of $\mathcal L_{F,G}$ with respect to
	the trace inner product (see \eqref{eq:lyapunov-adjoint}). \\
	
	$\spec(\mathcal A)$ & Spectrum of the linear operator $\mathcal A$. \\
	
	$r(\mathcal A)$ & Spectral radius of the linear operator $\mathcal A$. \\
	
	$\gamma(F,G)$ & Spectral abscissa of $\mathcal L_{F,G}$
	(see \eqref{eq:ms-abscissa}). \\
	
	$\alpha,\beta$ & Function and parameter, respectively, in the
	exponentially weighted discounting function $w(r)=e^{-\beta r}\alpha(r)$
	(see \eqref{eq:exponentially-tilted-kernel}). \\
	
	$A_\beta$ & Drift matrix after the exponential change of variables
	(see \eqref{eq:shifted-drift}). \\
	
	$P_0$ & Undiscounted cost matrix for the uncontrolled system
	(see \eqref{eq:P0}). \\
	
	$P_{0,\beta}$ & Undiscounted cost matrix for the transformed system
	with zero control (see \eqref{eq:P0-beta}). \\
	
	$\tau,\tau_\beta$ & Constants in the existence conditions
	(see \eqref{eq:tau} and \eqref{eq:tau-beta}, respectively). \\
	
	$M(P),N(P)$ & Matrices used in completing the square
	(see \eqref{eq:MN}). \\
	
	$\mathcal L_P,\gamma_P$ & Lyapunov operator associated with the
	closed-loop system $(A+B\Psi(P),C+D\Psi(P))$ and the spectral
	abscissa of this operator (see \eqref{eq:closed-loop-operator}). \\
	
	$\mathcal V(P)$ & Map defined by the right-hand side of the equilibrium
	integral equation (see \eqref{eq:fixed-point}). \\
	
	$\mathcal V_T(P)$ & Map obtained by truncating the integration interval
	in $\mathcal V(P)$ to $[0,T]$ (see \eqref{eq:truncated-map}). \\
	
	$P_T$ & A solution of the truncated equation $P_T=\mathcal V_T(P_T)$
	(see \eqref{eq:truncation-fixed-point}). \\
	
\end{longtable}
\endgroup

\subsection{Problem formulation and time-invariant equilibria}\label{subsec:problem}

Let $A,C\in\R^{n\times n}$, $B,D\in\R^{n\times m}$,
$Q\in\Sn$, $R\in\mathbb S^m$, and $S\in\R^{n\times m}$
be constant matrices.
For an initial pair $(t,x)\in[0,\infty)\times\R^n$, consider
\begin{equation}\label{eq:state}
	\left\{
	\begin{aligned}
		dX(s)&=[AX(s)+Bu(s)]\,ds+[CX(s)+Du(s)]\,dW(s),
		\qquad s\ge t,\\
		X(t)&=x.
	\end{aligned}
	\right.
\end{equation}
We impose the following standing assumptions.
\begin{taggedassumption}{(A1)}\label{ass:stability}
	The uncontrolled system $(A,C)$ is $L^2$-stable.
\end{taggedassumption}
\begin{taggedassumption}{(A2)}\label{ass:cost}
	$Q=Q^T$, $R=R^T>0$, and $\bar Q:=Q-SR^{-1}S^T>0$.
\end{taggedassumption}
\begin{taggedassumption}{(A3)}\label{ass:discount}
	The discounting function $w$ is continuously differentiable and satisfies
	\begin{equation}\label{eq:discount-weight}
		w(0)=1,\q\hbox{and}\q w(r)>0,\q w'(r)\le0\q \hbox{for}\q r\ge0.
	\end{equation}
\end{taggedassumption}

By \eqref{eq:discount-weight}, we have $0<w\le1$.
By \ref{ass:cost}, $SR^{-1}S^T\ge0$, and hence $Q\ge\bar Q>0$.
For the initial pair $(t,x)$, define the set of admissible controls by
\begin{equation}\label{eq:admissible-controls}
	\mathcal U_{w}(t,x)
	:=
	\left\{
	u\in L^2_{\F,\mathrm{loc}}(t,\infty;\R^m):
	\E\int_t^\infty
	w(s-t)
	\bigl(|X(s;t,x,u)|^2+|u(s)|^2\bigr)\,ds<\infty
	\right\}.
\end{equation}
Here $X(\cdot;t,x,u)$ denotes the solution of \eqref{eq:state}
corresponding to $u$.
For $u\in\mathcal U_{w}(t,x)$, define the cost functional by
\begin{equation}\label{eq:cost}
	J(t,x;u)
	:=
	\E\int_t^\infty
	w(s-t)
	\bigl[X(s)^T QX(s)+2X(s)^T Su(s)+u(s)^T Ru(s)\bigr]\,ds.
\end{equation}

By \ref{ass:cost}, completing the square in the integrand of
\eqref{eq:cost} gives
\[
J(t,x;u)
=
\E\int_t^\infty
w(s-t)\bigl[X(s)^T\bar QX(s)
+\bigl(u(s)+R^{-1}S^TX(s)\bigr)^T
R\bigl(u(s)+R^{-1}S^TX(s)\bigr)\bigr]ds.
\]

For any $K\in\R^{m\times n}$, the running cost matrix under the
feedback control $u(s)=KX(s)$ is given by
\begin{equation}\label{def:feedbackQ}
	Q_K:=Q+SK+K^TS^T+K^TRK.
\end{equation}
Completing the square with respect to $K$ in \eqref{def:feedbackQ} gives
\begin{equation}\label{eq:QK-bound}
	Q_K
	=\bar Q+(K+R^{-1}S^T)^TR(K+R^{-1}S^T)
	\ge\bar Q>0.
\end{equation}
By \eqref{eq:admissible-controls}, any admissible control $u$ and its
corresponding state process $X$ are square integrable with weight $w(s-t)$.
Hence the cost in \eqref{eq:cost} is finite.
Moreover, the state equation \eqref{eq:state} is well posed on each
finite interval since $u\in L^2_{\F,\mathrm{loc}}(t,\infty;\R^m)$.
Under \ref{ass:stability}, the standard $L^2$ estimate for stable linear
stochastic systems gives $X\in L^2_{\F}(t,\infty;\R^n)$ for every
$u\in L^2_{\F}(t,\infty;\R^m)$.
Since $w\le1$ by \eqref{eq:discount-weight}, we have
\[
L^2_{\F}(t,\infty;\R^m)\subseteq\mathcal U_w(t,x).
\]
In particular, $\mathcal U_w(t,x)$ is nonempty.

More generally, suppose that for some $C_0>0$ and $\beta\ge0$,
$w(r)\le C_0e^{-\beta r}$ for all $r\ge0$.
Consider the exponentially weighted space
$L^2_{\F,\beta}(t,\infty;\R^m)$ defined in
Section~\ref{subsec:notation}.
For $u$ in this space, set $\widetilde u(r)=e^{-\beta (r-t)/2}u(r)$ and
$\widetilde X(r)=e^{-\beta (r-t)/2}X(r)$.
The drift matrix in the equation for $\widetilde X$ is $A-\beta I/2$.
By \ref{ass:stability}, \eqref{eq:spectral-shift}, and the equivalence of
\textup{(i)} and \textup{(ii)} in Lemma~\ref{lem:stochastic-lyapunov},
the system $(A-\beta I/2,C)$ is mean-square exponentially stable.
Applying the same $L^2$ estimate to the transformed system and using
$w(r)\le C_0e^{-\beta r}$, we obtain
\[
L^2_{\F,\beta}(t,\infty;\R^m)\subseteq\mathcal U_w(t,x).
\]
For $\beta>0$, the space $L^2_{\F,\beta}(t,\infty;\R^m)$ strictly contains
$L^2_{\F}(t,\infty;\R^m)$ and allows controls to grow exponentially
at a sufficiently small rate.
Admissibility is defined by \eqref{eq:admissible-controls}.
We do not require $u\in L^2_{\F}(t,\infty;\R^m)$.

The corresponding pre-committed problem is stated as follows.

\medskip
\noindent
\textbf{Problem (LQ-W).}
For a given initial pair $(t,x)$, minimize \eqref{eq:cost} over
$u\in\mathcal U_{w}(t,x)$.

\medskip
For exponential discounting, $w(t)=e^{-\rho t}$ with $\rho\ge0$,
Problem (LQ-W) is time consistent, and for the general non-exponential discounting function $w$,
the problems is time-inconsistent in general.
For exponential discounting, $w(t)=e^{-\rho t}$ with $\rho\ge0$,
Problem (LQ-W) is time consistent, and for the general non-exponential discounting function $w$,
the problem is time-inconsistent in general.
\noindent
For closed-loop equilibrium strategies in time-inconsistent control,
see Yong~\cite{Yong2012,Yong2017} and Bj\"ork, Khapko, and
Murgoci~\cite{BjorkKhapkoMurgoci2017}.
As in the sub-infinite horizon problem studied by Chen, Lou, and
Wang~\cite{ChenLouWang2026}, we consider time-invariant linear feedback.

Given a constant matrix $\Theta\in\R^{m\times n}$ and an initial pair
$(t,x)$, let $\bar X$ be the solution of the closed-loop state equation
\begin{equation}\label{eq:equilibrium-state}
	\left\{
	\begin{aligned}
		d\bar X(s)
		&=(A+B\Theta)\bar X(s)\,ds
		+(C+D\Theta)\bar X(s)\,dW(s),
		\qquad s\ge t,\\
		\bar X(t)&=x.
	\end{aligned}
	\right.
\end{equation}
For any $\varepsilon>0$ and $v\in L^2_{\F}(t,t+\varepsilon;\R^m)$,
define the perturbed control by
\begin{equation}\label{eq:variation-control}
	u^{\varepsilon,v}(s)
	=
	\begin{cases}
		v(s),&t\le s<t+\varepsilon,\\
		\Theta X^{\varepsilon,v}(s),&s\ge t+\varepsilon,
	\end{cases}
\end{equation}
where $X^{\varepsilon,v}$ is the solution of \eqref{eq:state}
corresponding to $u^{\varepsilon,v}$.

\begin{definition}\label{def:equilibrium}
	A constant matrix $\Theta\in\R^{m\times n}$ is called a
	\emph{time-invariant linear closed-loop equilibrium strategy}
	if the following conditions hold for every initial pair
	$(t,x)\in[0,\infty)\times\R^n$.
	\begin{enumerate}[(i)]
		\item \emph{Admissibility.} The corresponding closed-loop control
		satisfies
		\[
		\Theta\bar X\in\mathcal U_w(t,x).
		\]
		\item \emph{Equilibrium condition.} For every $\delta>0$ and every
		fixed $v\in L^2_{\F}(t,t+\delta;\R^m)$, we have
		\begin{equation}\label{eq:equilibrium-condition}
			\liminf_{\varepsilon\downarrow0}
			\frac{
				J(t,x;u^{\varepsilon,v})
				-J(t,x;\Theta\bar X)
			}{\varepsilon}
			\ge0.
		\end{equation}
		Here, for $0<\varepsilon<\delta$, we use the restriction of $v$
		to $[t,t+\varepsilon)$ in \eqref{eq:variation-control}.
	\end{enumerate}
\end{definition}

\begin{remark}\label{rem:equilibrium}
	Two points about Definition~\ref{def:equilibrium} are worth noting.
	\begin{enumerate}[(i)]
		\item As in \cite{ChenLouWang2026}, our definition is motivated by
		\cite{EkelandLazrak2010,HuJinZhou2012,BjorkKhapkoMurgoci2017,Yong2017}.
		Condition \eqref{eq:equilibrium-condition} means that, at any time $t$,
		the decision maker cannot reduce the cost to first order in $\varepsilon$
		by deviating unilaterally from the prescribed strategy on
		$[t,t+\varepsilon)$ and resuming it at $t+\varepsilon$.
		We use the lower limit since the difference quotient need not
		converge for a general $v$.
		We also require the equilibrium strategy to be time invariant.
		
		\item In Definition~\ref{def:equilibrium}, there is no need to impose
		the additional condition $u^{\varepsilon,v}\in\mathcal U_w(t,x)$.
		Write $\Phi_\Theta=\Phi_{A+B\Theta,C+D\Theta}$.
		By part \textup{(i)} of the definition, $\Theta\bar X$ belongs to
		$\mathcal U_w(t,x)$ for every initial pair $(t,x)$.
		It follows from \eqref{eq:admissible-controls} that the matrix
		\[
		K_\Theta:=\E\int_0^\infty
		w(r)\Phi_\Theta(r)^T
		(I_n+\Theta^T\Theta)\Phi_\Theta(r)\,dr
		\]
		is finite.
		Let $\xi=X^{\varepsilon,v}(t+\varepsilon)$.
		Since $v\in L^2_{\F}(t,t+\delta;\R^m)$, we have
		$\E|\xi|^2<\infty$ for $0<\varepsilon<\delta$.
		By \eqref{eq:variation-control}, we have
		$u^{\varepsilon,v}(s)=\Theta X^{\varepsilon,v}(s)$ for
		$s\ge t+\varepsilon$.
		The Brownian increments after $t+\varepsilon$ are independent of
		$\mathcal F_{t+\varepsilon}$. Thus, conditioning on
		$\mathcal F_{t+\varepsilon}$ and using $w(r+\varepsilon)\le w(r)$,
		we obtain
		\[
		\begin{aligned}
			\E\int_{t+\varepsilon}^\infty
			w(s-t)
			\left(
			|X^{\varepsilon,v}(s)|^2+
			|u^{\varepsilon,v}(s)|^2
			\right)\,ds
			\le\E[\xi^TK_\Theta\xi]<\infty.
		\end{aligned}
		\]
		On the interval $[t,t+\varepsilon]$, the integral in
		\eqref{eq:admissible-controls} is also finite by the square integrability
		of $v$ and the well-posedness of the state equation.
		Therefore, $u^{\varepsilon,v}\in\mathcal U_w(t,x)$.
	\end{enumerate}
\end{remark}

Motivated by  Yong~\cite{Yong2017},
we consider the following infinite-horizon equilibrium Riccati equation:
\begin{align}\label{eq:continuation-family-equation}
	0={}&\partial_s\Sigma(s;t)
	+\Sigma(s;t)[A+B\Gamma(s)]
	+[A+B\Gamma(s)]^T\Sigma(s;t)\nn\\
	&+[C+D\Gamma(s)]^T\Sigma(s;t)[C+D\Gamma(s)]+w(s-t)Q_{\Gamma(s)},
	\qquad 0\le t\le s<\infty,
\end{align}
where $Q_{\Gamma(s)}$ is defined by \rf{def:feedbackQ}, and
\begin{equation}\label{eq:continuation-family-feedback}
	\Gamma(s)
	=-[R+D^T\Sigma(s;s)D]^{-1}
	[B^T\Sigma(s;s)+D^T\Sigma(s;s)C+S^T].
\end{equation}
Since the system coefficients and the cost matrices are independent of
time and the discount weight depends only on the time difference $s-t$,
we seek a solution of the form
\begin{equation}\label{eq:stationary-ansatz}
	\Gamma(s)\equiv\Theta,\qquad
	\Sigma(s;t)=\Sigma_\Theta(s-t).
\end{equation}
Writing $r=s-t$ in \eqref{eq:continuation-family-equation} gives
\begin{align}\label{eq:continuation-equation}
	0={}&\dot\Sigma_\Theta(r)
	+\Sigma_\Theta(r)(A+B\Theta)
	+(A+B\Theta)^T\Sigma_\Theta(r)\notag\\
	&+(C+D\Theta)^T\Sigma_\Theta(r)(C+D\Theta)
	+w(r)Q_\Theta,
	\qquad r\ge0.
\end{align}
For a constant matrix $\Theta$, write
$\Phi_\Theta:=\Phi_{A+B\Theta,C+D\Theta}$ and define
\begin{equation}\label{eq:continuation-matrix}
	\Sigma_\Theta(r)
	:=
	\E\int_0^\infty w(r+s)
	\Phi_\Theta(s)^T
	Q_\Theta
	\Phi_\Theta(s)\,ds,
	\qquad r\ge0.
\end{equation}
If $\Sigma_\Theta(0)$ is finite, then $\Sigma_\Theta(r)$ is finite for
every $r\ge0$ by the monotonicity of $w$.
In \eqref{eq:continuation-matrix}, we first take the expectation of the
integrand and then make the change of variables $q=r+s$.
Differentiating the resulting integral with respect to $r$, we see that
$\Sigma_\Theta\in C^1([0,\infty);\Sn)$ and that $\Sigma_\Theta$
satisfies \eqref{eq:continuation-equation}.
By \eqref{eq:stationary-ansatz}, we have $\Gamma(s)=\Theta$ and
$\Sigma(s;s)=\Sigma_\Theta(0)$. Substituting these identities into
the feedback relation \eqref{eq:continuation-family-feedback} gives
\begin{equation}\label{eq:stationary-feedback}
	\Theta
	=-[R+D^T\Sigma_\Theta(0)D]^{-1}
	[B^T\Sigma_\Theta(0)+D^T\Sigma_\Theta(0)C+S^T].
\end{equation}

\begin{theorem}\label{thm:verification}
	Suppose that \ref{ass:stability}--\ref{ass:discount} hold. Let $\Theta\in\R^{m\times n}$
	be a constant matrix. Then the following statements hold.
	\begin{enumerate}[(i)]
		\item The matrix $\Sigma_\Theta(0)$ in
		\eqref{eq:continuation-matrix} is finite if and only if
		$\Theta\bar X\in\mathcal U_w(t,x)$ for every initial pair
		$(t,x)\in[0,\infty)\times\R^n$.
		In this case, $\Sigma_\Theta(0)>0$ and
		\[
		J(t,x;\Theta\bar X)=x^T\Sigma_\Theta(0)x,
		\qquad (t,x)\in[0,\infty)\times\R^n.
		\]
		
		\item Suppose that $\Sigma_\Theta(0)$ is finite.
		Then $\Theta$ is a time-invariant linear closed-loop equilibrium
		strategy if and only if \eqref{eq:stationary-feedback} holds.
	\end{enumerate}
	Consequently, the relations $\Theta=\Psi(P)$ and $P=\Sigma_\Theta(0)$
	establish a one-to-one correspondence between the solutions
	$P$ of the AIE \eqref{eq:main} and the time-invariant
	linear closed-loop equilibrium strategies $\Theta$.
\end{theorem}

The proof of Theorem~\ref{thm:verification} is given in
Appendix~\ref{app:verification}.

\begin{remark}
We may assume $w(0)=1$ in \ref{ass:discount} without loss of generality.
Indeed, if $w(0)=c>0$, then $\mathcal U_{w/c}(t,x)=\mathcal U_w(t,x)$
for every initial pair $(t,x)$. Replacing $w$ by $w/c$ and
$(Q,R,S)$ by $(cQ,cR,cS)$ also leaves the cost functional
\eqref{eq:cost} unchanged. Thus, the two problems have the same equilibrium strategies.
\end{remark}

\subsection{Lyapunov operators and positive semigroups}\label{subsec:stability}

To study the mean-square exponential stability of the closed-loop system
and to prove the estimate for the spectral abscissa in
Lemma~\ref{lem:uniform-margin}, we recall some properties of stochastic
Lyapunov equations. We also show that the Lyapunov operator has a nonzero
positive semidefinite eigenmatrix corresponding to its spectral abscissa.

For each $t\ge0$, define a bounded linear operator on $\Sn$ by
\begin{equation}\label{eq:positive-semigroup}
	\mathscr T_{F,G}(t):\Sn\longrightarrow\Sn,
	\qquad
	\mathscr T_{F,G}(t)Z
	:=
	\mathbb E\!\left[
	\Phi_{F,G}(t)^T Z\Phi_{F,G}(t)
	\right].
\end{equation}
A linear operator $\mathcal A:\Sn\to\Sn$ is called \emph{positive} if
$\mathcal A(\Sp)\subseteq\Sp$, that is,
\[
Z\ge0\quad\Longrightarrow\quad \mathcal A(Z)\ge0.
\]
By \eqref{eq:positive-semigroup}, for
$Z\ge0$ and every $x\in\R^n$,
\[
x^T[\mathscr T_{F,G}(t)Z]x
=\E\bigl[(\Phi_{F,G}(t)x)^T Z(\Phi_{F,G}(t)x)\bigr]\ge0,
\]
so $\mathscr T_{F,G}(t)$ is a positive operator.
The semigroup in \cite[Proposition~4.8]{ChenLouWang2026} leaves $\Sn$
invariant. Its restriction to $\Sn$, namely
$\{\mathscr T_{F,G}(t)\}_{t\ge0}$, is therefore a strongly continuous
semigroup of positive linear operators.
Applying It\^o's formula to $\Phi_{F,G}(t)^T Z\Phi_{F,G}(t)$, we see
that the generator of this semigroup is the stochastic Lyapunov operator $\mathcal L_{F,G}$, which is defined by
\begin{equation}\label{eq:lyapunov-operator}
	\mathcal L_{F,G}(Z):=F^T Z+ZF+G^T ZG,\qq \forall Z\in\dbS^n,
\end{equation}
so that
\begin{equation}\label{eq:semigroup-generated-by-L}
	\mathscr T_{F,G}(t)=e^{t\mathcal L_{F,G}}.
\end{equation}
Thus $e^{t\mathcal L_{F,G}}$ is a positive operator for every $t\ge0$.
By linearity, it also preserves the matrix order, i.e.,
\[
Z_1\le Z_2
\quad\Longrightarrow\quad
e^{t\mathcal L_{F,G}}Z_1\le e^{t\mathcal L_{F,G}}Z_2.
\]
The spectral abscissa of $\mathcal L_{F,G}$ is defined by
\begin{equation}\label{eq:ms-abscissa}
	\gamma(F,G)
	:=
	\max\{\operatorname{Re}z:z\in\spec(\mathcal L_{F,G})\}.
\end{equation}
By \eqref{eq:lyapunov-operator}, for any $\beta\in\R$, we have
\begin{equation}\label{eq:spectral-shift}
	\mathcal L_{F-\frac{\beta}{2}I,G}
	=\mathcal L_{F,G}-\beta I,
	\qquad
	\gamma\left(F-\frac{\beta}{2}I,G\right)
	=\gamma(F,G)-\beta.
\end{equation}

Let $\mathcal L_{F,G}^*$ denote the adjoint of $\mathcal L_{F,G}$
with respect to the trace inner product. Thus, for any $X,Z\in\Sn$,
\[
\tr\bigl(\mathcal L_{F,G}(X)Z\bigr)
=\tr\bigl(X\mathcal L_{F,G}^*(Z)\bigr).
\]
By \eqref{eq:lyapunov-operator} and the cyclic property of the trace,
we have
\begin{equation}\label{eq:lyapunov-adjoint}
	\mathcal L_{F,G}^*(Z)
	=FZ+ZF^T+GZG^T
	=\mathcal L_{F^T,G^T}(Z).
\end{equation}
Fix an orthonormal basis of $\Sn$ with respect to the trace inner product.
In this basis, the matrices representing $\mathcal L_{F,G}$ and
$\mathcal L_{F,G}^*$ are transposes of each other.
Hence the two operators have the same complex spectrum.
It follows from \eqref{eq:ms-abscissa} and \eqref{eq:lyapunov-adjoint} that
\begin{equation}\label{eq:adjoint-spectrum}
	\gamma(F^T,G^T)=\gamma(F,G).
\end{equation}
For any $X,Z\in\Sn$ and $r\ge0$, the definition of the adjoint and
the power series expansion of $e^{r\mathcal L_{F,G}}$ give
\begin{equation}\label{eq:adjoint-semigroup}
	\tr\bigl((e^{r\mathcal L_{F,G}}X)Z\bigr)
	=\tr\bigl(X(e^{r\mathcal L_{F,G}^*}Z)\bigr).
\end{equation}
In particular, if $\mathcal L_{F,G}^*(Z)=\gamma(F,G)Z$, then
$e^{r\mathcal L_{F,G}^*}Z=e^{r\gamma(F,G)}Z$.
Substituting this into the right-hand side of \eqref{eq:adjoint-semigroup}
gives
\[
\tr\bigl((e^{r\mathcal L_{F,G}}X)Z\bigr)
=e^{r\gamma(F,G)}\tr(XZ).
\]

We next characterize the mean-square exponential stability of the system
$(F,G)$ in terms of the spectral abscissa $\gamma(F,G)$ and the Lyapunov
equation.

\begin{lemma}\label{lem:stochastic-lyapunov}
	For a linear stochastic system $(F,G)$, the following conditions are equivalent.
	\begin{enumerate}[(i)]
		\item $(F,G)$ is mean-square exponentially stable.
		\item $\gamma(F,G)<0$.
		\item For every $Y\in\Spp$, the equation
		\begin{equation}\label{eq:stochastic-lyapunov-equation}
			\mathcal L_{F,G}(X)+Y=0
		\end{equation}
		admits a unique symmetric solution $X$, and $X>0$.
		\item There exists $X\in\Spp$ such that
		$\mathcal L_{F,G}(X)<0$.
	\end{enumerate}
	When these conditions hold, for every $Y\in\Sn$, equation
	\eqref{eq:stochastic-lyapunov-equation} has a unique symmetric solution, given by
	\begin{equation}\label{eq:lyapunov-representation}
		X=
		\mathbb E\int_0^\infty
		\Phi_{F,G}(t)^T Y\Phi_{F,G}(t)\,dt.
	\end{equation}
	If $Y\ge0$, then $X\ge0$. If $Y>0$, then $X>0$.
\end{lemma}

\begin{proof}
 Recall from Section~\ref{subsec:notation} that $L^2$-stability
and mean-square exponential stability are equivalent.
Combining this fact with \cite[Lemma~2.2]{SunYong2018}, we obtain the
equivalence of \textup{(i)}, \textup{(iii)}, and \textup{(iv)} in
Lemma~\ref{lem:stochastic-lyapunov} and the integral representation
\eqref{eq:lyapunov-representation}.
	The assertions for $Y\ge0$ and $Y>0$ follow from
	\eqref{eq:lyapunov-representation}, since $\Phi_{F,G}$ has continuous
	sample paths and $\Phi_{F,G}(0)=I_n$.
	It remains to prove the equivalence of \textup{(i)} and \textup{(ii)}.
	Write $L=\mathcal L_{F,G}$ and $\mathscr T(t)=e^{tL}$, and use the
	operator norm induced by the spectral norm on $\Sn$. For every $Z\in\Sn$
	with $\|Z\|\le1$, the inequalities $-I\le Z\le I$ and positivity
	of $\mathscr T(t)$ give
	\[
	-\mathscr T(t)I\le\mathscr T(t)Z\le\mathscr T(t)I.
	\]
	Thus $\|\mathscr T(t)Z\|\le\|\mathscr T(t)I\|$, with equality for $Z=I$.
	Hence the operator norm of $\mathscr T(t)$ is attained at $I$.
	By \eqref{eq:positive-semigroup} and \eqref{eq:semigroup-generated-by-L},
	we obtain
	\[
	\|\mathscr T(t)\|=\|\mathscr T(t)I\|
	=\sup_{|x|=1}\E|\Phi_{F,G}(t)x|^2.
	\]
	Consequently, the estimate in \eqref{eq:ms-stability-definition}
	is equivalent to the existence of
	$c,\omega>0$ such that
	\[
	\|e^{tL}\|\le ce^{-\omega t},\qquad t\ge0.
	\]
	By the spectral criterion for exponential stability in finite dimensions,
	this estimate holds if and only if all the eigenvalues of $L$ have
	negative real parts. Thus, \textup{(i)} $\Longleftrightarrow$ \textup{(ii)}.
\end{proof}

By Lemma~\ref{lem:stochastic-lyapunov}, the system $(F,G)$ is
mean-square exponentially stable if and only if $\gamma(F,G)<0$.
To prove the uniform estimate for the spectral abscissa in
Lemma~\ref{lem:uniform-margin}, we also need to show that $\gamma(F,G)$
is a real eigenvalue of $\mathcal L_{F,G}$ with a corresponding nonzero
positive semidefinite eigenmatrix.

To this end, we first recall the Perron--Frobenius theorem for
the cone $\Sp$ of positive semidefinite matrices
(see \cite[Section~26.1, Fact~5]{SchneiderTam2007}).

\begin{lemma}\label{lem:cone-perron-frobenius}
	Let $\mathcal A:\Sn\to\Sn$ be a positive linear operator.
	Then the spectral radius $r(\mathcal A)$ is a nonnegative real eigenvalue
	of $\mathcal A$, and there exists a nonzero matrix $H\in\Sp$ such that
	\[
	\mathcal A(H)=r(\mathcal A)H.
	\]
\end{lemma}

By \eqref{eq:positive-semigroup} and \eqref{eq:semigroup-generated-by-L},
$e^{t\mathcal L_{F,G}}$ is a positive operator for every $t\ge0$.
We next apply Lemma~\ref{lem:cone-perron-frobenius} to $e^{t\mathcal L_{F,G}}$
and use the spectral mapping theorem to relate its spectral radius to the
spectral abscissa of $\mathcal L_{F,G}$.

\begin{lemma}\label{lem:positive-direction}
	For any $F,G\in\R^{n\times n}$, there exists a nonzero matrix $H\ge0$
	such that
	\begin{equation}\label{eq:positive-spectral-direction}
		\mathcal L_{F,G}(H)=\gamma(F,G)H.
	\end{equation}
\end{lemma}

\begin{proof}
	Write $L:=\mathcal L_{F,G}$ and $\gamma:=\gamma(F,G)$.
	Since $\spec(L)$ is finite, we can choose $t_0>0$ such that
	\begin{equation}\label{eq:small-time-no-aliasing}
		t_0\max_{z\in\spec(L)}|\operatorname{Im}z|<\pi.
	\end{equation}
	By \eqref{eq:small-time-no-aliasing}, the map $z\mapsto e^{t_0z}$
	is one-to-one on $\spec(L)$.
	Indeed, if $z_1,z_2\in\spec(L)$ satisfy $e^{t_0z_1}=e^{t_0z_2}$, then
	\[
	t_0(z_1-z_2)\in2\pi\mathrm i\mathbb Z.
	\]
	On the other hand, by \eqref{eq:small-time-no-aliasing},
	\[
	t_0|\operatorname{Im}z_1-\operatorname{Im}z_2|<2\pi,
	\]
	and hence $z_1=z_2$.
	By the spectral mapping theorem, we have
	\begin{equation}\label{eq:spectral-mapping}
		\spec(e^{t_0L})=\{e^{t_0z}:z\in\spec(L)\}.
	\end{equation}
	This, together with \eqref{eq:ms-abscissa}, gives
	\[
	\begin{aligned}
		r(e^{t_0L})
		=\max_{z\in\spec(L)}|e^{t_0z}|
		=\max_{z\in\spec(L)}e^{t_0\operatorname{Re}z}
		=e^{t_0\gamma}.
	\end{aligned}
	\]
	Applying Lemma~\ref{lem:cone-perron-frobenius} to the positive operator
	$e^{t_0L}$, we obtain a nonzero matrix $H\ge0$ such that
	\begin{equation}\label{eq:perron-semigroup-eigenmatrix}
		e^{t_0L}H=e^{t_0\gamma}H.
	\end{equation}
	Moreover, it follows from \eqref{eq:perron-semigroup-eigenmatrix}
	that $e^{t_0\gamma}\in\spec(e^{t_0L})$.
	By \eqref{eq:spectral-mapping}, there exists $z_0\in\spec(L)$ such that
	\[
	e^{t_0z_0}=e^{t_0\gamma}.
	\]
	It follows that
	\[
	\operatorname{Re}z_0=\gamma,\qquad t_0\operatorname{Im}z_0\in2\pi\mathbb Z.
	\]
	By \eqref{eq:small-time-no-aliasing}, we must have $\operatorname{Im}z_0=0$.
	Hence
	\begin{equation}\label{eq:abscissa-is-eigenvalue}
		\gamma\in\spec(L).
	\end{equation}
	Define
		\[
		g(z):=
		\begin{cases}
			\dfrac{e^{t_0z}-e^{t_0\gamma}}{z-\gamma},&z\ne\gamma,\\[2mm]
			t_0e^{t_0\gamma},&z=\gamma.
		\end{cases}
		\]
	Since the above quotient has a removable singularity at $z=\gamma$,
	$g$ is an entire function. By \eqref{eq:abscissa-is-eigenvalue} and the fact
	that $z\mapsto e^{t_0z}$ is one-to-one on $\spec(L)$, we have $g(z)\ne0$
	for every $z\in\spec(L)$. By the spectral mapping theorem,
	\[
	\spec(g(L))=\{g(z):z\in\spec(L)\},
	\]
	so that $0\notin\spec(g(L))$. Hence $g(L)$ is invertible.
On the other hand, the factorization
	\[
	e^{t_0z}-e^{t_0\gamma}=g(z)(z-\gamma)
	\]
	and \eqref{eq:perron-semigroup-eigenmatrix} give
	\[
	\begin{aligned}
		0=(e^{t_0L}-e^{t_0\gamma}I)H
		=g(L)(L-\gamma I)H.
	\end{aligned}
	\]
	Since $g(L)$ is invertible, we have
	\[
	(L-\gamma I)H=0,
	\]
	which proves \eqref{eq:positive-spectral-direction}.
\end{proof}

\subsection{Exponential change of variables}\label{subsec:exponential-tilting}

To extend Theorem~\ref{thm:existence} to the discounting functions considered
in Corollary~\ref{thm:exponent}, we establish the correspondence between
the state equations, cost functionals, admissible control sets, and
AIEs before and after the exponential
change of variables.

Let $\beta\ge0$ and suppose that $\alpha$ satisfies
\begin{equation}\label{eq:alpha-assumptions}
	\alpha\in C^1([0,\infty)),\qquad
	\alpha(0)=1,\qquad
	\alpha(r)>0,\qquad
	\alpha'(r)\le0,\qquad r\ge0.
\end{equation}
Set
\begin{equation}\label{eq:exponentially-tilted-kernel}
	w(r):=e^{-\beta r}\alpha(r).
\end{equation}
By \eqref{eq:alpha-assumptions} and
\eqref{eq:exponentially-tilted-kernel}, the discounting function $w$
satisfies \ref{ass:discount}.
Moreover, since $\alpha\le1$, for $\beta>0$ we have
\[
\int_0^\infty w(r)\,dr\le\frac1\beta.
\]
For the state equation \eqref{eq:state} with initial pair $(t,x)$, set
\begin{equation}\label{eq:shifted-drift}
	A_\beta:=A-\frac{\beta}{2}I.
\end{equation}
For $r\ge t$, define
\begin{equation}\label{eq:tilted-processes}
	\widetilde X(r):=e^{-\beta (r-t)/2}X(r),
	\qquad
	\widetilde u(r):=e^{-\beta (r-t)/2}u(r).
\end{equation}
Applying It\^o's formula to $e^{-\beta (r-t)/2}X(r)$ and using
\eqref{eq:state}, we obtain
\begin{equation}\label{eq:tilted-state}
	\left\{
	\begin{aligned}
		&d\widetilde X(r)
		=[A_\beta\widetilde X(r)+B\widetilde u(r)]\,dr
		+[C\widetilde X(r)+D\widetilde u(r)]\,d W(r),\\
		&\widetilde X(t)=x.
	\end{aligned}
	\right.
\end{equation}
Substituting \eqref{eq:exponentially-tilted-kernel} and
\eqref{eq:tilted-processes} into the cost functional \eqref{eq:cost}, we obtain
\begin{equation}\label{eq:tilted-cost}
	\begin{aligned}
		J(t,x;u)
		=\E\int_t^\infty\alpha(r-t)\bigl[
		\widetilde X(r)^TQ\widetilde X(r)
		+2\widetilde X(r)^TS\widetilde u(r)
		+\widetilde u(r)^TR\widetilde u(r)
		\bigr]\,dr.
	\end{aligned}
\end{equation}
Similarly, by \eqref{eq:exponentially-tilted-kernel} and
\eqref{eq:tilted-processes}, we have
\begin{equation}\label{eq:tilted-admissibility}
	\begin{aligned}
		\E\int_t^\infty\alpha(r-t)
		\bigl(|\widetilde X(r)|^2+|\widetilde u(r)|^2\bigr)\,dr
		=
		\E\int_t^\infty w(s-t)
		\bigl(|X(s)|^2+|u(s)|^2\bigr)\,ds.
	\end{aligned}
\end{equation}
Since both the transformation in \eqref{eq:tilted-processes} and its
inverse preserve square integrability on every finite interval,
it follows from \eqref{eq:admissible-controls} and
\eqref{eq:tilted-admissibility} that $u\in\mathcal U_w(t,x)$ if and
only if $\widetilde u$ is admissible for the state equation
\eqref{eq:tilted-state} with discounting function $\alpha$.
Moreover, by \eqref{eq:tilted-processes}, for any time-invariant feedback
matrix $\Theta$, $u(r)=\Theta X(r)$ if and only if
$\widetilde u(r)=\Theta\widetilde X(r)$.

We next consider the relation between the AIEs \rf{eq:main}
before and after the exponential change of variables.
Since the expression for the feedback matrix $\Psi(P)$ in
\eqref{eq:feedback} does not involve the drift matrix $A$,
replacing $A$ by $A_\beta$ leaves the expression for $\Psi(P)$ unchanged.
By \eqref{eq:intro-fundamental} and \eqref{eq:shifted-drift}, the
fundamental solution matrix of the transformed closed-loop system
$(A_\beta+B\Psi(P),C+D\Psi(P))$ is
\begin{equation}\label{eq:tilted-fundamental-matrix}
	\widetilde\Phi_P(r):=e^{-\beta r/2}\Phi_P(r).
\end{equation}
Substituting \eqref{eq:exponentially-tilted-kernel} and
\eqref{eq:tilted-fundamental-matrix} into the AIE
\eqref{eq:main} and using \eqref{def:feedbackQ}, we obtain
\begin{equation}\label{eq:shifted-fixed-point}
	P=
	\E\int_0^\infty
	\alpha(r)\widetilde\Phi_P(r)^T
	Q_{\Psi(P)}
	\widetilde\Phi_P(r)\,dr.
\end{equation}
Thus, equation \eqref{eq:main} is equivalent to
\eqref{eq:shifted-fixed-point}.

By \ref{ass:stability}, \eqref{eq:spectral-shift}, and
Lemma~\ref{lem:stochastic-lyapunov}, the system $(A_\beta,C)$ is
mean-square exponentially stable.
For the closed-loop system with feedback matrix $\Psi(P)$,
it follows from \eqref{eq:spectral-shift} that
\begin{equation}\label{eq:closed-loop-spectral-shift}
	\begin{aligned}
		\gamma(A_\beta+B\Psi(P),C+D\Psi(P))
		=
		\gamma(A+B\Psi(P),C+D\Psi(P))-\beta.
	\end{aligned}
\end{equation}
Consequently, by Lemma~\ref{lem:stochastic-lyapunov}, the transformed
closed-loop system is mean-square exponentially stable if and only if
\[
\gamma(A+B\Psi(P),C+D\Psi(P))<\beta.
\]
If the transformed closed-loop system is mean-square exponentially
stable, then combining \eqref{eq:ms-stability-definition} and
\eqref{eq:tilted-fundamental-matrix} gives
\[
\E|\Phi_P(r)x|^2
\le ce^{(\beta-\omega)r}|x|^2,
\qquad r\ge0,\quad x\in\R^n,
\]
where $c,\omega>0$.
When $\beta>0$, the above estimate allows the second moment of the state
of the original closed-loop system to grow, but its exponential growth
rate is strictly less than $\beta$.

Finally, consider the case where the state equation \eqref{eq:state}
remains unchanged and only the discounting function is changed.
By $w\le\alpha$ in \eqref{eq:exponentially-tilted-kernel} and
\eqref{eq:admissible-controls}, we have
$\mathcal U_\alpha(t,x)\subseteq\mathcal U_w(t,x)$.
This inclusion can be strict.
For example, suppose that $\alpha$ is nonintegrable, and take
$A=-1$, $B=C=D=0$, $\beta>0$, and $u\equiv1$.
In this case, the state process is $X(s)=e^{-(s-t)}x$.
Since $\int_0^\infty w(r)\,dr\le1/\beta$,
we have $u\in\mathcal U_w(t,x)$,
whereas $\int_0^\infty\alpha(r)\,dr=\infty$ implies
$u\notin\mathcal U_\alpha(t,x)$.

\section{Main results}\label{sec:solvability}

\subsection{Existence of  equilibria}\label{subsec:existence}

By \ref{ass:stability}, \ref{ass:cost}, and Lemma~\ref{lem:stochastic-lyapunov},
there is a unique $P_0>0$ satisfying
\begin{equation}\label{eq:P0}
	\mathcal L_{A,C}(P_0)+Q
	=A^TP_0+P_0A+C^TP_0C+Q=0,
\end{equation}
and
\begin{equation}\label{eq:P0-representation}
	P_0
	=\E\int_0^\infty
	\Phi_{A,C}(t)^TQ\Phi_{A,C}(t)\,dt.
\end{equation}
By \eqref{eq:cost}, $x^TP_0x$ is the cost in the absence of control
and discounting when the initial state is $x$.
Define
\begin{equation}\label{eq:tau}
	\tau:=\sup_{x\ne0}\frac{x^TP_0x}{x^T\bar Qx}.
\end{equation}
Since $P_0>0$ and $\bar Q>0$, we have $0<\tau<\infty$.
By the definition of $\tau$ in \eqref{eq:tau}, we obtain
\begin{equation}\label{eq:P0-tau-bound}
	P_0\le\tau\bar Q.
\end{equation}

To study the solvability of the AIE \eqref{eq:main},
we add the following assumption to \ref{ass:stability}--\ref{ass:discount}.

\begin{taggedassumption}{(A4)}\label{ass:integral}
	The discounting function $w$ satisfies
	\[
	\int_0^\infty w(t)\,dt>\tau.
	\]
\end{taggedassumption}

\begin{theorem}\label{thm:existence}
	Let \ref{ass:stability}--\ref{ass:integral} hold.
	Then the AIE \eqref{eq:main} admits at least one
	positive definite solution.
	Moreover, there exists a constant $\eta>0$ such that every
	solution $P$ of \eqref{eq:main} satisfies
	\begin{equation}\label{eq:prior-bound}
		0<P\le P_0,\qquad
		\gamma(A+B\Psi(P),C+D\Psi(P))<-\eta.
	\end{equation}
	Consequently, the corresponding closed-loop system
	$(A+B\Psi(P),C+D\Psi(P))$
	is mean-square exponentially stable, and then $\Psi(P)$ is a time-invariant
	linear closed-loop equilibrium strategy.
\end{theorem}

The proof of Theorem~\ref{thm:existence} is given in
Section~\ref{sec:proof}.
We next give several corollaries.

\begin{corollary}\label{cor:nonintegrable}
	Let \ref{ass:stability}--\ref{ass:discount} hold, and suppose that
	\[
	\int_0^\infty w(t)\,dt=\infty.
	\]
	Then the AIE \eqref{eq:main} admits at least one
	positive definite solution, and every solution satisfies
	the conclusions of Theorem~\ref{thm:existence}.
\end{corollary}

\begin{proof}
	The nonintegrability of the discounting function $w$ ensures that
	\ref{ass:integral} holds. The conclusion follows from
	Theorem~\ref{thm:existence}.
\end{proof}

We next use the exponential change of variables in
Section~\ref{subsec:exponential-tilting} to extend
Theorem~\ref{thm:existence} to discounting functions of the form
$w(t)=e^{-\beta t}\alpha(t)$.

For $\beta\ge0$, let $A_\beta=A-\beta I/2$.
By \ref{ass:stability}, \eqref{eq:spectral-shift}, and
Lemma~\ref{lem:stochastic-lyapunov}, the system $(A_\beta,C)$ is
mean-square exponentially stable.
Consequently, there is a unique $P_{0,\beta}>0$ satisfying
\begin{equation}\label{eq:P0-beta}
	\begin{aligned}
		\mathcal L_{A_\beta,C}(P_{0,\beta})+Q
		=A^TP_{0,\beta}+P_{0,\beta}A
		+C^TP_{0,\beta}C-\beta P_{0,\beta}+Q=0.
	\end{aligned}
\end{equation}
Correspondingly, define
\begin{equation}\label{eq:tau-beta}
	\tau_\beta
	:=\sup_{x\ne0}
	\frac{x^TP_{0,\beta}x}{x^T\bar Qx}.
\end{equation}
Combining the integral representation \eqref{eq:lyapunov-representation}
in Lemma~\ref{lem:stochastic-lyapunov} with
\eqref{eq:semigroup-generated-by-L} and \eqref{eq:spectral-shift}, we obtain
\[
\begin{aligned}
	P_{0,\beta}
	=\int_0^\infty
	e^{t\mathcal L_{A_\beta,C}}Q\,dt
	=\int_0^\infty
	e^{-\beta t}e^{t\mathcal L_{A,C}}Q\,dt.
\end{aligned}
\]
Since $\beta\ge0$, $Q>0$, and the semigroup is positive,
it follows from \eqref{eq:P0-representation} that
\[
0<P_{0,\beta}\le P_0.
\]
Combining \eqref{eq:tau} and \eqref{eq:tau-beta}, we obtain
$0<\tau_\beta\le\tau$.

\begin{corollary}\label{thm:exponent}
	Let \ref{ass:stability}--\ref{ass:cost} hold, let $\beta\ge0$, and suppose that
	$\alpha$ satisfies \eqref{eq:alpha-assumptions}.
	If
	\begin{equation}\label{eq:tilted-existence-condition}
		\int_0^\infty\alpha(t)\,dt>\tau_\beta,
	\end{equation}
	then, for the discounting function
	$w(t)=e^{-\beta t}\alpha(t)$,
	the AIE \eqref{eq:main} admits at least one
	positive definite solution.
	Moreover, there exists a constant $\eta>0$ such that every
	solution $P$ satisfies
	\begin{equation}\label{eq:prior-bound-relative}
		\begin{aligned}
			0<P\le P_{0,\beta},\qquad
			\gamma(A+B\Psi(P),C+D\Psi(P))
			<\beta-\eta.
		\end{aligned}
	\end{equation}
	The corresponding closed-loop system
	$(A_\beta+B\Psi(P),C+D\Psi(P))$
	is mean-square exponentially stable, and $\Psi(P)$ is a time-invariant
	linear closed-loop equilibrium strategy for the original problem.
\end{corollary}

\begin{proof}
	By \eqref{eq:alpha-assumptions}, the discounting function $\alpha$
	satisfies \ref{ass:discount}.
	Since the system $(A_\beta,C)$ is mean-square exponentially stable
	and the exponential change of variables leaves the cost matrices
	$Q,R,S$ unchanged, the transformed control problem satisfies
	\ref{ass:stability}--\ref{ass:discount}.
	On the other hand, by \eqref{eq:P0-beta}, \eqref{eq:tau-beta},
	and \eqref{eq:tilted-existence-condition}, the transformed control
	problem also satisfies \ref{ass:integral}.
	Applying Theorem~\ref{thm:existence} to the system, cost functional,
	and AIE corresponding to the matrices
	$A_\beta,B,C,D,Q,R,S$ and the discounting function $\alpha$,
	we conclude that equation \eqref{eq:shifted-fixed-point}
	admits at least one positive definite solution.
	Moreover, there exists $\eta>0$ such that every solution $P$
	of \eqref{eq:shifted-fixed-point} satisfies
	\[
	0<P\le P_{0,\beta},\qquad
	\gamma(A_\beta+B\Psi(P),C+D\Psi(P))<-\eta.
	\]
	By the equivalence between equations \eqref{eq:main} and
	\eqref{eq:shifted-fixed-point} established in
	Section~\ref{subsec:exponential-tilting},
	equation \eqref{eq:main} also admits at least one positive
	definite solution.
	The spectral abscissa estimate in \eqref{eq:prior-bound-relative}
	then follows from \eqref{eq:closed-loop-spectral-shift}.
	Finally, by \eqref{eq:alpha-assumptions} and
	\eqref{eq:exponentially-tilted-kernel}, the discounting function $w$
	satisfies \ref{ass:discount}.
	Applying Theorem~\ref{thm:verification} to the original control
	problem, we conclude that $\Psi(P)$ is a time-invariant linear
	closed-loop equilibrium strategy.
\end{proof}

\subsection{Examples}\label{subsec:example}

For a system satisfying \ref{ass:stability}--\ref{ass:cost}, we can obtain $P_0$
from \eqref{eq:P0} and then compute $\tau$ by \eqref{eq:tau}.
For a discounting function satisfying \ref{ass:discount}, if its integral
exceeds $\tau$, then by Theorem~\ref{thm:existence},
the AIE \eqref{eq:main} admits a positive definite
solution.

We next use Theorem~\ref{thm:existence} and
Corollary~\ref{thm:exponent} to give solvability conditions for
the AIE associated with several classes of
discounting functions.

\begin{example}[Power discounting function and its exponentially weighted form]\label{ex:power}
	Let
	\[
	w(t)=(1+\lambda t)^{-p},
	\qquad \lambda>0,\quad p>0.
	\]
	This discounting function satisfies \ref{ass:discount}, and
	\[
	\int_0^\infty w(t)\,dt
	=
	\begin{cases}
		\infty,&0<p\le1,\\[1mm]
		\dfrac{1}{\lambda(p-1)},&p>1.
	\end{cases}
	\]
	Thus, when $0<p\le1$, \ref{ass:integral} holds.
	When $p>1$, \ref{ass:integral} holds if and only if
	\[
	\lambda(p-1)\tau<1.
	\]
	When \ref{ass:integral} holds, it follows from Theorem~\ref{thm:existence}
	that the AIE \eqref{eq:main} admits a positive
	definite solution, and the closed-loop system associated with every
	solution is mean-square exponentially stable.
	
	For the exponentially weighted power discounting function
	$w(t)=e^{-\beta t}(1+\lambda t)^{-p}$ with $\beta>0$, take
	$\alpha(t)=(1+\lambda t)^{-p}$.
	By the above integral calculation, if $0<p\le1$, or if $p>1$ and
	$\lambda(p-1)\tau_\beta<1$, then $\alpha$ satisfies
	\eqref{eq:tilted-existence-condition}.
	Consequently, by Corollary~\ref{thm:exponent},
	the AIE \eqref{eq:main} admits a positive definite
	solution, and every solution satisfies
	\eqref{eq:prior-bound-relative}.
\end{example}


\subsection{Counterexample}\label{subsec:counter-example}

For every integrable discounting function whose instantaneous discount rate
tends to zero, we construct below a two-dimensional deterministic LQ
control problem satisfying \ref{ass:stability}--\ref{ass:discount} such that equation
\eqref{eq:main} has no solution for sufficiently large $\kappa$.
Thus, even for a deterministic system whose system matrix $A$
is Hurwitz, \ref{ass:stability}--\ref{ass:discount} alone do not ensure the solvability of
the equation.

\begin{proposition}\label{prop:integrable-counterexample}
	Let $w$ satisfy \ref{ass:discount} and assume
	\begin{equation}\label{eq:counter-kernel-assumptions}
		\int_0^\infty w(t)\,dt<\infty,
		\qquad
		h(t):=-\frac{w'(t)}{w(t)}\longrightarrow0,
		\qquad t\to\infty.
	\end{equation}
	Set
	\[
	A=
	\begin{pmatrix}
		0&-1\\
		1&-1
	\end{pmatrix},
	\qquad
	B=
	\begin{pmatrix}
		0\\1
	\end{pmatrix},
	\qquad
	C=D=S=0,
	\qquad
	R=1,
	\]
	and, for each $\kappa>0$, take the state weighting matrix to be
	$Q=Q_\kappa$, where
	\begin{equation}\label{eq:Qkappa}
		Q_\kappa
		:=
		\begin{pmatrix}
			1&\kappa\\
			\kappa&\kappa^2+1
		\end{pmatrix}.
	\end{equation}
	Then $A$ is Hurwitz, and for every $\kappa>0$ we have $Q_\kappa>0$.
	There exists $\kappa_0=\kappa_0(w)>0$ such that, for every
	$\kappa\ge\kappa_0$, equation \eqref{eq:main} has no solution in
	$\mathbb S^2$.
\end{proposition}

The proof first applies integration by parts to the AIE
to obtain a positive definite matrix $H$ and uses its diagonal entries
to estimate the relevant parameters.
We then use the integrability of the discounting function $w$ to obtain
a $\kappa$-independent upper bound for $P_{11}$.
Finally, the positive definiteness of $H$ yields an inequality in
$\kappa$. Its left-hand side grows quadratically in $\kappa$, while its
right-hand side grows at most linearly, leading to a contradiction.

The proof of Proposition~\ref{prop:integrable-counterexample} is given
in Appendix~\ref{app:counterexample}.

\begin{remark}
	Proposition~\ref{prop:integrable-counterexample} applies, in particular,
	to the discounting function
	\[
	w(t)=\sum_{i=1}^N c_i(1+\lambda_i t)^{-p_i},
	\]
	where
	\[
	c_i>0,\qquad
	\sum_{i=1}^N c_i=1,\qquad
	\lambda_i>0,\qquad
	p_i>1.
	\]
	Under the above conditions, $w$ satisfies \ref{ass:discount}.
	Moreover,
	\[
	\int_0^\infty w(t)\,dt
	=\sum_{i=1}^N\frac{c_i}{\lambda_i(p_i-1)}
	<\infty.
	\]
	Differentiating $w$, we obtain
	\[
	\begin{aligned}
		-\frac{w'(t)}{w(t)}
		=
		\sum_{i=1}^N
		\frac{c_i(1+\lambda_i t)^{-p_i}}{w(t)}
		\frac{p_i\lambda_i}{1+\lambda_i t}
		\le
		\max_{1\le i\le N}
		\frac{p_i\lambda_i}{1+\lambda_i t}
		\longrightarrow0,
		\qquad t\to\infty.
	\end{aligned}
	\]
	Therefore, this discounting function satisfies
	\eqref{eq:counter-kernel-assumptions}, and hence
	Proposition~\ref{prop:integrable-counterexample} applies.
\end{remark}

Combining Example~\ref{ex:power} and
Proposition~\ref{prop:integrable-counterexample},
we conclude that, for the power discounting function $w(t)=(1+t)^{-p}$ with $p>0$,
equation \eqref{eq:main} admits a solution for all control systems
and cost matrices satisfying \ref{ass:stability}--\ref{ass:cost} if and only if
$0<p\le1$.
Indeed, when $p>1$, the discounting function is integrable and
\[
-\frac{w'(t)}{w(t)}
=\frac{p}{1+t}\longrightarrow0,
\qquad t\to\infty.
\]
Thus, for every $p>1$, Proposition~\ref{prop:integrable-counterexample}
can be used to construct a system satisfying \ref{ass:stability}--\ref{ass:discount}
for which the AIE has no solution.

\section{Proof of the main results}\label{sec:proof}

\subsection{Solvability of the truncated equation and a priori estimates}

For $P\in\Sn$, set
\begin{equation}\label{eq:MN}
	M(P):=R+D^TPD,\qquad
	N(P):=B^TP+D^TPC+S^T.
\end{equation}
By \eqref{eq:feedback}, whenever $M(P)$ is invertible, we have
$\Psi(P)=-M(P)^{-1}N(P)$.
In this case, for any $K\in\R^{m\times n}$, using the definition
of the Lyapunov operator in \eqref{eq:lyapunov-operator} together
with \eqref{def:feedbackQ} and completing the square, we obtain
\begin{align}\label{eq:square-completion}
	\mathcal L_{A+BK,C+DK}(P)+Q_K
	=
	&\mathcal L_{A,C}(P)+Q-N(P)^TM(P)^{-1}N(P)\notag\\
	&	+(K-\Psi(P))^TM(P)(K-\Psi(P)).
\end{align}
Whenever $M(P)$ is invertible, set
\begin{equation}\label{eq:closed-loop-operator}
	\begin{aligned}
		\mathcal L_P
		:=\mathcal L_{A+B\Psi(P),C+D\Psi(P)},\qq
		\gamma_P
		:=\gamma(A+B\Psi(P),C+D\Psi(P)).
	\end{aligned}
\end{equation}
By \eqref{eq:semigroup-generated-by-L},
the right-hand side of the AIE \eqref{eq:main}
can be written as
\begin{equation}\label{eq:fixed-point}
	\mathcal V(P):=
	\int_0^\infty
	w(t)e^{t\mathcal L_P}Q_{\Psi(P)}\,dt.
\end{equation}
Whenever $M(P)$ is invertible and the matrix integral in
\eqref{eq:fixed-point} converges absolutely, $\mathcal V(P)$ is well defined.
For any $T>0$, replacing the upper limit of integration
in \eqref{eq:fixed-point} by $T$, we define
\begin{equation}\label{eq:truncated-map}
	\mathcal V_T(P):=
	\int_0^T
	w(t)e^{t\mathcal L_P}Q_{\Psi(P)}\,dt.
\end{equation}
Since the integration interval $[0,T]$ is finite,
the invertibility of $M(P)$ suffices for $\mathcal V_T(P)$ to be
well defined. No assumption of mean-square exponential stability
of the closed-loop system is needed.

\begin{lemma}\label{lem:apriori-bound}
	Let \ref{ass:stability}--\ref{ass:discount} hold.
	\begin{enumerate}[(i)]
		\item For any $T\in(0,\infty)$, the truncated equation
		\begin{equation}\label{eq:truncation-fixed-point}
			P_T=\mathcal V_T(P_T)
		\end{equation}
		admits at least one solution, and every solution satisfies $0<P_T\le P_0$.
		\item Every solution $P$ of the AIE
		\eqref{eq:main} satisfies $0<P\le P_0$.
	\end{enumerate}
\end{lemma}

\begin{proof}
	\textup{(i)} For any finite $T>0$, take $\rho>\|P_0\|$ and set
	\[
	K_\rho:=\{P\in\Sn:0\le P\le\rho I\}.
	\]
	For $P\in K_\rho$, define the scaling factor
	\[
	\theta_T(P):=
	\frac{1}{\max\{1,\|\mathcal V_T(P)\|/\rho\}}.
	\]
	Since $M(P)\ge R>0$,
	the map $\Psi(P)$ defined by \eqref{eq:feedback}
	is continuous on $K_\rho$.
	Hence the integrand in \eqref{eq:truncated-map}
	is continuous on $[0,T]\times K_\rho$,
	and $\mathcal V_T$ is continuous on $K_\rho$.
	By positivity of the semigroup, $w(0)=1$, and
	the inequality $Q_{\Psi(P)}\ge\bar Q>0$ in
	\eqref{eq:QK-bound}, we have $\mathcal V_T(P)>0$.
	Moreover, by the definition of $\theta_T(P)$,
	\[
	0<\theta_T(P)\le1,\qquad
	\|\theta_T(P)\mathcal V_T(P)\|\le\rho.
	\]
	Thus $P\mapsto\theta_T(P)\mathcal V_T(P)$
	is a continuous self-map of the compact convex set $K_\rho$.
	By Brouwer's fixed point theorem (see \cite{GranasDugundji2003}),
	there exists $P_T\in K_\rho$ such that
	\begin{equation}\label{eq:scaled-fixed-point}
		P_T=\theta_T\mathcal V_T(P_T),\qquad
		\theta_T:=\theta_T(P_T).
	\end{equation}
	
	Set $Q_T=Q_{\Psi(P_T)}$ and
	$Y_T(t)=e^{t\mathcal L_{P_T}}Q_T$.
	By positivity of the semigroup, we have $Y_T(t)\ge0$.
	Applying $\mathcal L_{P_T}$ to both sides of
	\eqref{eq:scaled-fixed-point}, using \eqref{eq:truncated-map} and
	$\dot Y_T(t)=\mathcal L_{P_T}(Y_T(t))$, and then integrating by parts,
	we obtain
	\[
	\begin{aligned}
		\mathcal L_{P_T}(P_T)
		&=\theta_T\int_0^T w(t)\mathcal L_{P_T}(Y_T(t))\,dt
		=\theta_T\int_0^T w(t)\dot Y_T(t)\,dt\\
		&=\theta_T\bigl[w(t)Y_T(t)\bigr]_0^T
		-\theta_T\int_0^T w'(t)Y_T(t)\,dt.
	\end{aligned}
	\]
	Since $w(0)=1$ and $Y_T(0)=Q_T$, we obtain
	\begin{equation}\label{eq:truncation}
		\begin{aligned}
			\mathcal L_{P_T}(P_T)+Q_T
			=(1-\theta_T)Q_T+\theta_Tw(T)Y_T(T)
			-\theta_T\int_0^T w'(t)Y_T(t)\,dt
			\ge0.
		\end{aligned}
	\end{equation}
	The last inequality follows from $0<\theta_T\le1$,
	$Q_T>0$, $Y_T(t)\ge0$, and $w'\le0$.
	Taking $K=\Psi(P_T)$ in \eqref{eq:square-completion},
	we see that the last quadratic term vanishes.
	Combining this with \eqref{eq:truncation} and $M(P_T)>0$
	gives $\mathcal L_{A,C}(P_T)+Q\ge0.$
	By \eqref{eq:P0},
	\[
	\mathcal L_{A,C}(P_0-P_T)
	=-[\mathcal L_{A,C}(P_T)+Q].
	\]
	Using Lemma~\ref{lem:stochastic-lyapunov}, in particular the integral
	representation \eqref{eq:lyapunov-representation}, we obtain
	\[
	P_0-P_T
	=\int_0^\infty
	e^{t\mathcal L_{A,C}}
	[\mathcal L_{A,C}(P_T)+Q]\,dt
	\ge0.
	\]
	Therefore, $0<P_T\le P_0.$
	If $\theta_T<1$,
	then by the definition of $\theta_T$ and
	\eqref{eq:scaled-fixed-point}, we have $\|P_T\|=\rho$,
	which contradicts $\|P_T\|\le\|P_0\|<\rho$.
	Hence $\theta_T=1$, i.e.,
	$P_T=\mathcal V_T(P_T)$.
	This proves that the truncated AIE
	admits at least one positive definite solution.
	For any solution $P$ of the truncated equation,
	the integral representation in \eqref{eq:truncated-map}
	gives $P>0$, and hence $M(P)>0$.
	Taking $P_T=P$ and $\theta_T=1$ in the above argument
	for the a priori estimate, we again obtain $0<P\le P_0$.
	
	\medskip
	\noindent\textup{(ii)} Let $P$ be any solution of the equilibrium
	equation \eqref{eq:main}.
	By \eqref{eq:fixed-point}, we have $P>0$.
	Set $K=\Psi(P)$ and $Y(t)=e^{t\mathcal L_P}Q_K$.
	For any finite $T>0$, integrating by parts as in
	\eqref{eq:truncation}, we obtain
	\[
	\begin{aligned}
		\mathcal L_P\left(\int_0^T w(t)Y(t)\,dt\right)+Q_K
		=w(T)Y(T)-\int_0^T w'(t)Y(t)\,dt
		\ge0.
	\end{aligned}
	\]
	Since $P=\mathcal V(P)$, letting $T\to\infty$
	on the left-hand side of the above inequality gives
	$\mathcal L_P(P)+Q_K\ge0$.
	Taking $K=\Psi(P)$ in \eqref{eq:square-completion} and using
	$M(P)>0$, we obtain $\mathcal L_{A,C}(P)+Q\ge0$.
	By \ref{ass:stability}, \eqref{eq:P0}, and \eqref{eq:lyapunov-representation},
	the same argument as in \textup{(i)} yields $P\le P_0$.
\end{proof}

\begin{remark}
	Fix $T>0$. For each initial time $t$, changing the upper limit of
	integration in both \eqref{eq:admissible-controls} and \eqref{eq:cost}
	from $\infty$ to $t+T$ yields a sub-infinite-horizon stochastic LQ
	problem with discounting function $w$ and a cross term.
	The corresponding AIE is precisely the truncated
	equation \eqref{eq:truncation-fixed-point}.
	In particular, when $w\equiv1$ and $S=0$, the map $\mathcal V_T$
	in \eqref{eq:truncated-map} coincides on $\Sp$ with the map $\Pi$
	defined by Chen, Lou, and Wang~\cite[(4.13)--(4.15)]{ChenLouWang2026}.
	Moreover, the proof of the a priori estimate in
	Lemma~\ref{lem:apriori-bound}\textup{(i)} is similar to that of
	\cite[Proposition~4.10]{ChenLouWang2026}.
\end{remark}

\subsection{Uniform estimate of the spectral abscissa}

\begin{lemma}\label{lem:uniform-margin}
	Let \ref{ass:stability}--\ref{ass:integral} hold. There exist constants $T_0,\eta>0$
	such that the following assertions hold.
	\begin{enumerate}[(i)]
		\item For any $T\in[T_0,\infty)$, every solution $P_T$ of
		the truncated equation \eqref{eq:truncation-fixed-point} satisfies
		\begin{equation}\label{eq:uniform-margin}
			\gamma_{P_T}<-\eta.
		\end{equation}
		\item Every solution $P$ of the AIE
		\eqref{eq:main} satisfies $\gamma_P<-\eta$.
	\end{enumerate}
\end{lemma}

\begin{proof}
	\textup{(i)} For any finite $T>0$, let $P_T$ be any solution
	of the truncated equation \eqref{eq:truncation-fixed-point}.
	Set $Q_T=Q_{\Psi(P_T)}$.
	By \eqref{eq:lyapunov-adjoint}, the adjoint operator
	of $\mathcal L_{P_T}$ is given by
	\[
	\mathcal L_{P_T}^*
	=\mathcal L_{(A+B\Psi(P_T))^T,\,(C+D\Psi(P_T))^T}.
	\]
	By \eqref{eq:adjoint-spectrum} and
	Lemma~\ref{lem:positive-direction},
	we can choose $Z_T\ge0$ with $\tr Z_T=1$ such that
	\[
	\mathcal L_{P_T}^*(Z_T)=\gamma_{P_T}Z_T.
	\]
	Consequently,
	$e^{t\mathcal L_{P_T}^*}Z_T=e^{t\gamma_{P_T}}Z_T$.
	Taking the trace inner product of both sides of
	\eqref{eq:truncation-fixed-point} with $Z_T$,
	we obtain from \eqref{eq:truncated-map} and
	\eqref{eq:adjoint-semigroup} that
	\begin{align}\label{eq:weighted-trace}
		\tr(P_TZ_T)
		=\int_0^T w(t)
		\tr\bigl(Q_T(e^{t\mathcal L_{P_T}^*}Z_T)\bigr)\,dt
		=\tr(Q_TZ_T)\int_0^T w(t)e^{t\gamma_{P_T}}\,dt.
	\end{align}
	By Lemma~\ref{lem:apriori-bound}\textup{(i)} and
	\eqref{eq:P0-tau-bound}, we have $0<P_T\le P_0\le\tau\bar Q$.
	By \eqref{eq:QK-bound}, we have $Q_T\ge\bar Q>0$.
	Combining these inequalities with $Z_T\ge0$ and $\tr Z_T=1$,
	we obtain from \eqref{eq:weighted-trace} that
	\begin{equation}\label{eq:moment-bound}
		\int_0^T w(t)e^{t\gamma_{P_T}}\,dt
		=\frac{\tr(P_TZ_T)}{\tr(Q_TZ_T)}
		\le\frac{\tr(P_0Z_T)}{\tr(\bar QZ_T)}
		\le\tau.
	\end{equation}
	By \ref{ass:integral}, we can choose $T_0>0$ such that
	\[
	\int_0^{T_0}w(t)\,dt>\tau.
	\]
	By continuity of the integral with respect to $\eta$,
	we can further choose $\eta>0$ sufficiently small such that
	\begin{equation}\label{eq:strict-window}
		\int_0^{T_0}w(t)e^{-\eta t}\,dt>\tau.
	\end{equation}
	For any $T\ge T_0$, if $\gamma_{P_T}\ge-\eta$,
	then by \eqref{eq:moment-bound} and \eqref{eq:strict-window},
	\[
	\tau
	\ge\int_0^T w(t)e^{t\gamma_{P_T}}\,dt
	\ge\int_0^{T_0}w(t)e^{-\eta t}\,dt
	>\tau,
	\]
	which is a contradiction.
	Hence $\gamma_{P_T}<-\eta$.
	
	\medskip
	\noindent\textup{(ii)} Let $P$ be any solution of the equilibrium
	equation \eqref{eq:main}.
	The same argument used to select $Z_T$ in \textup{(i)} yields a matrix
	$Z\ge0$ with $\tr Z=1$ such that $\mathcal L_P^*(Z)=\gamma_P Z$.
	By positivity of the semigroup, Lemma~\ref{lem:apriori-bound}\textup{(ii)},
	\eqref{eq:P0-tau-bound}, and \eqref{eq:QK-bound}, we have
	\[
	\mathcal V_{T_0}(P)\le\mathcal V(P)=P\le P_0\le\tau\bar Q\le\tau Q_{\Psi(P)}.
	\]
	We take the trace inner product of each term above with $Z$.
	As in the derivation of \eqref{eq:weighted-trace}, we use
	\eqref{eq:adjoint-semigroup} to compute $\tr(\mathcal V_{T_0}(P)Z)$.
	Since $\tr(Q_{\Psi(P)}Z)>0$, we obtain
	\[
	\int_0^{T_0}w(t)e^{t\gamma_P}\,dt
	=\frac{\tr(\mathcal V_{T_0}(P)Z)}{\tr(Q_{\Psi(P)}Z)}
	\le\frac{\tr(PZ)}{\tr(Q_{\Psi(P)}Z)}
	\le\tau.
	\]
	If $\gamma_P\ge-\eta$, the above inequality contradicts
	\eqref{eq:strict-window}.
	Hence $\gamma_P<-\eta$.
\end{proof}

\begin{remark}
	Note that, for a general discounting function $w$, absolute convergence
	of the matrix integral in \eqref{eq:fixed-point} does not imply
	mean-square exponential stability of the corresponding closed-loop
	system.
	This stability is not assumed a priori in the proofs of
	Lemma~\ref{lem:apriori-bound}\textup{(ii)} and
	Lemma~\ref{lem:uniform-margin}\textup{(ii)}.
	In fact, under \ref{ass:stability}--\ref{ass:integral}, it follows from
	Lemma~\ref{lem:uniform-margin}\textup{(ii)} and
	Lemma~\ref{lem:stochastic-lyapunov} that, for every solution
	of the AIE \eqref{eq:main}, the corresponding
	closed-loop system is mean-square exponentially stable.
\end{remark}

\subsection{Proof of the existence theorem}

\begin{proof}[Proof of Theorem~\ref{thm:existence}]
	Take the constants $T_0,\eta>0$ given in
	Lemma~\ref{lem:uniform-margin}\textup{(i)}.
	By Lemma~\ref{lem:apriori-bound}\textup{(i)},
	we can choose $T_j\ge T_0$ with $T_j\to\infty$,
	and corresponding solutions $P_{T_j}$ of the truncated equations
	such that
	\[
	P_{T_j}=\mathcal V_{T_j}(P_{T_j}),
	\qquad
	0<P_{T_j}\le P_0.
	\]
	Thus we can extract a convergent subsequence
	(still denoted by $P_{T_j}$) such that
	\[
	P_{T_j}\to P_*,
	\qquad 0\le P_*\le P_0.
	\]
	For any $0\le P\le P_0$, we have $M(P)\ge R>0$.
	It follows from \eqref{eq:feedback} and
	\eqref{eq:closed-loop-operator} that
	$P\mapsto\mathcal L_P$ is continuous on $\{P\in\Sn:0\le P\le P_0\}$.
	By Lemma~\ref{lem:uniform-margin}\textup{(i)}
	and the continuity of the spectral abscissa, we obtain
	\[
	\gamma_{P_*}
	=\lim_{j\to\infty}\gamma_{P_{T_j}}
	\le-\eta<0.
	\]
	
	By the equivalence of \textup{(ii)} and \textup{(iii)} in
	Lemma~\ref{lem:stochastic-lyapunov},
	there exists $Y>0$ such that $\mathcal L_{P_*}(Y)=-I_n$.
	Since $\mathcal L_{P_{T_j}}\to\mathcal L_{P_*}$,
	for all sufficiently large $j$, we have
	$\mathcal L_{P_{T_j}}(Y)\le-\frac12 I_n$.
	Since $Y\le\|Y\|I_n$, we can choose, independently of $j$,
	a constant $\omega>0$ such that
	$\mathcal L_{P_{T_j}}(Y)\le-\omega Y$.
	By positivity of the semigroup,
	\[
	\frac{d}{dt}\left(e^{\omega t}e^{t\mathcal L_{P_{T_j}}}Y\right)
	=e^{\omega t}e^{t\mathcal L_{P_{T_j}}}
	\bigl(\mathcal L_{P_{T_j}}(Y)+\omega Y\bigr)\le0,
	\]
	and hence
	\[
	e^{t\mathcal L_{P_{T_j}}}Y\le e^{-\omega t}Y.
	\]
	Since $\lambda_{\min}(Y)I_n\le Y$, positivity of the semigroup
	and the identity for the operator norm in the proof of
	Lemma~\ref{lem:stochastic-lyapunov} yield
	\begin{equation}\label{eq:uniform-semigroup-estimate}
		\left\|e^{t\mathcal L_{P_{T_j}}}\right\|
		\le ce^{-\omega t},\qquad t\ge0,
	\end{equation}
	where $c=\|Y\|/\lambda_{\min}(Y)$ is independent of $j$.
	By $P_{T_j}\to P_*$, \eqref{eq:feedback},
	and \eqref{def:feedbackQ}, we have
	\[
	\Psi(P_{T_j})\to\Psi(P_*),\qquad
	Q_{\Psi(P_{T_j})}\to Q_{\Psi(P_*)}.
	\]
	Hence $c_1:=c\sup_j\|Q_{\Psi(P_{T_j})}\|<\infty$.
	By \eqref{eq:uniform-semigroup-estimate} and $0<w\le1$,
	for all sufficiently large $j$, we have
	\[
	\left\|\mathbf 1_{[0,T_j]}(t)w(t)e^{t\mathcal L_{P_{T_j}}}Q_{\Psi(P_{T_j})}\right\|
	\le c_1e^{-\omega t},\qquad t\ge0.
	\]
	For each fixed $t\ge0$, it follows from $T_j\to\infty$,
	$\mathcal L_{P_{T_j}}\to\mathcal L_{P_*}$, and the continuity
	of the matrix exponential that
	\[
	\mathbf 1_{[0,T_j]}(t)w(t)e^{t\mathcal L_{P_{T_j}}}Q_{\Psi(P_{T_j})}
	\longrightarrow w(t)e^{t\mathcal L_{P_*}}Q_{\Psi(P_*)}.
	\]
	Since $c_1e^{-\omega t}\in L^1(0,\infty)$, it follows from
	\eqref{eq:truncated-map}, \eqref{eq:truncation-fixed-point},
	and the dominated convergence theorem that
	\[
	\begin{aligned}
		P_*
		&=\lim_{j\to\infty}P_{T_j}\\
		&=\lim_{j\to\infty}
		\int_0^{T_j}w(t)e^{t\mathcal L_{P_{T_j}}}
		Q_{\Psi(P_{T_j})}\,dt\\
		&=\int_0^\infty w(t)e^{t\mathcal L_{P_*}}
		Q_{\Psi(P_*)}\,dt
		=\mathcal V(P_*).
	\end{aligned}
	\]
	Hence $P_*$ is a solution of the equilibrium
	equation \eqref{eq:main}.
	
	Finally, by Lemma~\ref{lem:apriori-bound}\textup{(ii)}
	and Lemma~\ref{lem:uniform-margin}\textup{(ii)},
	every solution $P$ of \eqref{eq:main} satisfies
	\[
	0<P\le P_0,\qquad
	\gamma(A+B\Psi(P),C+D\Psi(P))<-\eta.
	\]
	By Lemma~\ref{lem:stochastic-lyapunov},
	the corresponding closed-loop system is mean-square
	exponentially stable.
	It then follows from Theorem~\ref{thm:verification}
	that $\Psi(P)$ is a time-invariant linear closed-loop
	equilibrium strategy.
\end{proof}

\section{Concluding remarks}\label{sec:conclusion}

Under \ref{ass:stability}--\ref{ass:discount}, Theorem~\ref{thm:verification}
establishes the equivalence between time-invariant linear
closed-loop equilibrium strategies and solutions of
the AIE \eqref{eq:main}.
Theorem~\ref{thm:existence} shows that
when the discounting function satisfies \ref{ass:integral},
the AIE admits a positive definite solution,
and the closed-loop system corresponding to every
solution is mean-square exponentially stable.
In the proof, we first establish the solvability of the
truncated equation and an a priori matrix estimate by
applying Brouwer's fixed point theorem.
We then use the adjoint of the Lyapunov operator and
\ref{ass:integral} to obtain a uniform negative upper bound for
the spectral abscissa.
Finally, we apply the dominated convergence theorem to obtain
a solution of the infinite-horizon equilibrium Riccati equation.

Using the exponential change of variables in
Section~\ref{subsec:exponential-tilting},
Corollary~\ref{thm:exponent} extends the above existence result
to discounting functions of the form $w(t)=e^{-\beta t}\alpha(t)$,
where $\alpha$ satisfies \eqref{eq:alpha-assumptions}
and \eqref{eq:tilted-existence-condition}.
The corresponding solutions satisfy
\eqref{eq:prior-bound-relative},
and the transformed closed-loop system is mean-square
exponentially stable.

On the other hand, Proposition~\ref{prop:integrable-counterexample}
shows that for integrable discounting functions whose instantaneous
discount rate tends to zero, \ref{ass:stability}--\ref{ass:discount} alone are
insufficient to guarantee the solvability of the equilibrium AIE.
Together with Example~\ref{ex:power}, this shows that
the integrability of the discounting function alone does not
determine the solvability of the AIE.

\appendix

\section{Proof of Theorem~\ref{thm:verification}}\label{app:verification}

\begin{proof}
	\textup{(i)} Fix $\Theta\in\R^{m\times n}$ and set
	$H(r)=w(r)\Phi_\Theta(r)^TQ_\Theta\Phi_\Theta(r)$.
	By \eqref{eq:QK-bound}, $Q_\Theta\ge\bar Q>0$, and hence $H(r)\ge0$.
	Since the closed-loop system is time-homogeneous, for any initial
	pair $(t,x)$ we have
	\[
	\E\int_0^\infty x^TH(r)x\,dr
	=\E\int_t^\infty w(s-t)\bar X(s)^TQ_\Theta\bar X(s)\,ds.
	\]
	Here both sides may be $+\infty$.
	If for every initial pair $(t,x)$ we have
	$\Theta\bar X\in\mathcal U_w(t,x)$, then the right-hand side
	is finite by \eqref{eq:admissible-controls}.
	Taking $x$ to be each of the standard basis vectors
	$e_1,\ldots,e_n$ in turn and summing, we obtain
	\[
	\E\int_0^\infty\|H(r)\|\,dr
	\le\E\int_0^\infty\tr H(r)\,dr
	=\sum_{i=1}^n\E\int_0^\infty e_i^TH(r)e_i\,dr<\infty.
	\]
	Thus the matrix integral in \eqref{eq:continuation-matrix}
	converges absolutely at $r=0$.
	
	Conversely, if $\Sigma_\Theta(0)$ is finite, then
	$Q_\Theta\ge\bar Q>0$ gives
	\[
	\lambda_{\min}(\bar Q)\E\int_t^\infty w(s-t)|\bar X(s)|^2\,ds
	\le x^T\Sigma_\Theta(0)x<\infty.
	\]
	Since $|\Theta\bar X(s)|\le\|\Theta\|\,|\bar X(s)|$,
	it follows from \eqref{eq:admissible-controls} that
	$\Theta\bar X\in\mathcal U_w(t,x)$.
	In this case, by \eqref{eq:cost} and \eqref{eq:continuation-matrix},
	we have
	\[
	J(t,x;\Theta\bar X)=x^T\Sigma_\Theta(0)x
	=\E\int_0^\infty x^TH(r)x\,dr.
	\]
	For any $x\ne0$, the right-hand side is strictly positive since
	$x^TH(0)x=x^TQ_\Theta x>0$ and $H$ has continuous sample paths.
	Hence $\Sigma_\Theta(0)>0$.
	
	\medskip
	\noindent\textup{(ii)} Suppose now that $\Sigma_\Theta(0)$ is finite.
	By part \textup{(i)} of this theorem, the admissibility condition
	in Definition~\ref{def:equilibrium}\textup{(i)} holds.
	By Remark~\ref{rem:equilibrium}\textup{(ii)}, the perturbed control
	$u^{\varepsilon,v}$ is also admissible.
	Thus it suffices to show that the equilibrium condition in
	Definition~\ref{def:equilibrium}\textup{(ii)} is equivalent to
	\eqref{eq:stationary-feedback}.
	We proceed in three steps.
	
	\medskip
	\noindent\emph{Step 1\quad An identity for the cost difference.}
	Fix an initial pair $(t,x)$, $\delta>0$, and
	$v\in L^2_{\F}(t,t+\delta;\R^m)$.
	For $0\le r\le\delta$, set
	\[
	Y(r)=X(t+r;t,x,v),\qquad
	\widetilde v(r)=v(t+r),\qquad
	z(r)=\widetilde v(r)-\Theta Y(r).
	\]
	Let $W_t(r)=W(t+r)-W(t)$.
	Substituting $\widetilde v(r)=\Theta Y(r)+z(r)$
	into the state equation \eqref{eq:state}, we obtain
	\[
	\left\{
	\begin{aligned}
		dY(r)&=\bigl[(A+B\Theta)Y(r)+Bz(r)\bigr]\,dr\\
		&\quad+\bigl[(C+D\Theta)Y(r)+Dz(r)\bigr]\,dW_t(r),
		\qquad 0\le r\le\delta,\\
		Y(0)&=x.
	\end{aligned}
	\right.
	\]
	For $0<\varepsilon<\delta$, it follows from \eqref{eq:variation-control}
	and uniqueness of the solution to the state equation that
	$X^{\varepsilon,v}(t+r)=Y(r)$ for $0\le r\le\varepsilon$.
	Set $\ell(y,u)=y^TQy+2y^TSu+u^TRu$.
	By \eqref{eq:variation-control}, from time $t+\varepsilon$ onward,
	the perturbed control $u^{\varepsilon,v}$ uses the feedback matrix
	$\Theta$.
	In the integral over $[t+\varepsilon,\infty)$ in \eqref{eq:cost},
	the change of variables $s=t+\varepsilon+r$ gives the discount
	factor $w(\varepsilon+r)$.
	Conditioning this integral on $\mathcal F_{t+\varepsilon}$ and
	using the independence of Brownian increments together with
	\eqref{eq:continuation-matrix}, we obtain
	\begin{equation}\label{eq:variation-cost-decomposition}
		J(t,x;u^{\varepsilon,v})
		=\E\left[
		\int_0^\varepsilon w(r)\ell(Y(r),\widetilde v(r))\,dr
		+Y(\varepsilon)^T\Sigma_\Theta(\varepsilon)Y(\varepsilon)
		\right].
	\end{equation}
	Set
		\begin{align}
			M_\Theta(r)&:=w(r)R+D^T\Sigma_\Theta(r)D,\nn\\
			N_\Theta(r)&:=B^T\Sigma_\Theta(r)+D^T\Sigma_\Theta(r)C+w(r)S^T.\label{eq:variation-matrices}
		\end{align}
		First suppose that $v$ is bounded. By the moment estimates for
	linear stochastic differential equations,
	$\sup_{0\le r\le\delta}\E|Y(r)|^4<\infty$.
	Thus, on $[0,\varepsilon]$, the stochastic integral arising from
	the application of It\^o's formula to
	$Y(r)^T\Sigma_\Theta(r)Y(r)$ has mean zero.
	Taking expectations and using \eqref{eq:continuation-equation}
	to simplify the quadratic terms involving only $Y(r)$, we obtain
	\[
	\begin{aligned}
		&\E\bigl[Y(\varepsilon)^T\Sigma_\Theta(\varepsilon)
		Y(\varepsilon)\bigr]-x^T\Sigma_\Theta(0)x\\
		&=\E\int_0^\varepsilon
		\Bigl[-wY^TQ_\Theta Y+z^TD^T\Sigma_\Theta Dz
		+2z^T\bigl(B^T\Sigma_\Theta
		+D^T\Sigma_\Theta(C+D\Theta)\bigr)Y\Bigr]\,dr.
	\end{aligned}
	\]
	Here the argument $r$ has been suppressed in the integrand.
	On the other hand, by \eqref{def:feedbackQ}, we have
	\[
	\ell(y,\Theta y+z)
	=y^TQ_\Theta y+2z^T(R\Theta+S^T)y+z^TRz.
	\]
	Substituting both identities into \eqref{eq:variation-cost-decomposition}
	cancels the two terms involving $w(r)Y(r)^TQ_\Theta Y(r)$.
	Collecting the quadratic and linear terms in $z(r)$ and using
	the cost representation in part \textup{(i)} of this theorem
	and \eqref{eq:variation-matrices}, we obtain
	\begin{equation}\label{eq:variation-identity}
		\begin{aligned}
			J(t,x;u^{\varepsilon,v})-J(t,x;\Theta\bar X)
			=\E\int_0^\varepsilon
			\Bigl\{z(r)^TM_\Theta(r)z(r)
			+2z(r)^T\bigl[M_\Theta(r)\Theta+N_\Theta(r)\bigr]Y(r)\Bigr\}\,dr.
		\end{aligned}
	\end{equation}
	
	For a general $v\in L^2_{\F}(t,t+\delta;\R^m)$, set
	$v_k=v\mathbf 1_{\{|v|\le k\}}$ and denote the corresponding
	processes by $Y_k,z_k$.
	By the dominated convergence theorem, $v_k$ converges in
	$L^2_{\F}(t,t+\delta;\R^m)$ to $v$.
	By standard estimates for linear stochastic differential equations
	and the definitions of $z_k,z$, we obtain
	\[
	\sup_{0\le r\le\delta}\E|Y_k(r)-Y(r)|^2
	+\E\int_0^\delta|z_k(r)-z(r)|^2\,dr\longrightarrow0.
	\]
	Since $w,\Sigma_\Theta,M_\Theta,N_\Theta$ are bounded on $[0,\delta]$,
	\eqref{eq:variation-cost-decomposition} and the Cauchy--Schwarz
	inequality allow us to pass to the limit on both sides of
	\eqref{eq:variation-identity} for $v_k$ as $k\to\infty$.
	Thus the identity also holds for $v$.
	
	By $w(0)=1$, \eqref{eq:MN}, and \eqref{eq:variation-matrices},
	we have
	\[
	M_\Theta(0)=M(\Sigma_\Theta(0))>0,\qquad
	N_\Theta(0)=N(\Sigma_\Theta(0)).
	\]
	Consequently, \eqref{eq:stationary-feedback} is equivalent to
	\begin{equation}\label{eq:stationarity}
		M_\Theta(0)\Theta+N_\Theta(0)=0.
	\end{equation}
	
	\medskip
	\noindent\emph{Step 2\quad Necessity.}
	Suppose that the equilibrium condition in
	Definition~\ref{def:equilibrium}\textup{(ii)} holds.
	For any initial pair $(t,x)$, $\delta>0$, $a\in\R^m$, and $h\in\R$,
	take the control on $[t,t+\delta)$ to be $v\equiv\Theta x+ha$.
	By the mean-square continuity of $Y$, as $r\downarrow0$,
	we have $Y(r)\to x$ and $z(r)\to ha$ in $L^2$.
	It then follows from the continuity of $M_\Theta,N_\Theta$ that
	the expectation of the integrand on the right-hand side of
	\eqref{eq:variation-identity} is continuous at $r=0$.
	Thus, for this choice of $v$, the difference quotient in
	\eqref{eq:equilibrium-condition} has a limit.
	By \eqref{eq:equilibrium-condition} and \eqref{eq:variation-identity},
	we obtain
	\[
	0\le\lim_{\varepsilon\downarrow0}
	\frac{J(t,x;u^{\varepsilon,v})-J(t,x;\Theta\bar X)}{\varepsilon}
	=h^2a^TM_\Theta(0)a
	+2ha^T\bigl[M_\Theta(0)\Theta+N_\Theta(0)\bigr]x.
	\]
	The polynomial in $h$ on the right-hand side attains its minimum
	at $h=0$. Hence its linear coefficient vanishes, i.e.,
	\[
	a^T\bigl[M_\Theta(0)\Theta+N_\Theta(0)\bigr]x=0.
	\]
	Since $a,x$ are arbitrary, \eqref{eq:stationarity} follows,
	and hence \eqref{eq:stationary-feedback} holds.
	
	\medskip
	\noindent\emph{Step 3\quad Sufficiency.}
	Suppose that \eqref{eq:stationary-feedback} holds.
	For any initial pair $(t,x)$, any $\delta>0$, and any fixed
	$v\in L^2_{\F}(t,t+\delta;\R^m)$, we use the notation of Step~1.
	It follows from \eqref{eq:variation-matrices} and the continuous
	differentiability of $w,\Sigma_\Theta$ that $M_\Theta,N_\Theta$
	are also continuously differentiable.
	Together with $M_\Theta(0)>0$ and \eqref{eq:stationarity},
	this allows us to choose constants $\mu,b,\varepsilon_0>0$ such that
	\begin{equation}\label{eq:variation-matrix-bounds}
		M_\Theta(r)\ge\mu I_m,\qquad
		\|M_\Theta(r)\Theta+N_\Theta(r)\|\le br,
		\qquad 0\le r\le\varepsilon_0.
	\end{equation}
	Take $0<\varepsilon<\min\{\delta,\varepsilon_0\}$.
	Applying Young's inequality to the cross term in
	\eqref{eq:variation-identity} and using \eqref{eq:variation-matrix-bounds},
	we obtain, for $0\le r\le\varepsilon$,
	\[
	z(r)^TM_\Theta(r)z(r)
	+2z(r)^T\bigl[M_\Theta(r)\Theta+N_\Theta(r)\bigr]Y(r)
	\ge\frac{\mu}{2}|z(r)|^2-\frac{2b^2}{\mu}r^2|Y(r)|^2.
	\]
	By the state equation for $Y$ in Step~1, the Cauchy--Schwarz
	inequality, and It\^o's isometry, we have
	\[
	\E|Y(r)|^2\le 3|x|^2
	+c_0\int_0^r\bigl(\E|Y(s)|^2+\E|z(s)|^2\bigr)\,ds,
	\qquad 0\le r\le\varepsilon.
	\]
	Gronwall's inequality gives
	\[
	\sup_{0\le r\le\varepsilon}\E|Y(r)|^2
	\le c_1\left(|x|^2+\E\int_0^\varepsilon|z(r)|^2\,dr\right),
	\]
	where $c_0,c_1>0$ are independent of $\varepsilon$ and $v$.
	Set $c_2=2b^2c_1/(3\mu)$.
	Substituting the above estimates into \eqref{eq:variation-identity}
	and using $\int_0^\varepsilon r^2\,dr=\varepsilon^3/3$, we obtain
	\[
	\begin{aligned}
		&J(t,x;u^{\varepsilon,v})-J(t,x;\Theta\bar X)\\
		&\q\ge\frac{\mu}{2}\E\int_0^\varepsilon|z(r)|^2\,dr
		-\frac{2b^2}{\mu}\int_0^\varepsilon r^2\E|Y(r)|^2\,dr\\
		&\q\ge\left(\frac{\mu}{2}-c_2\varepsilon^3\right)
		\E\int_0^\varepsilon|z(r)|^2\,dr-c_2\varepsilon^3|x|^2.
	\end{aligned}
	\]
	Take $\varepsilon$ sufficiently small so that
	$c_2\varepsilon^3\le\mu/2$.
	Then the first term in the last line is nonnegative, and hence
	\begin{equation}\label{eq:variation-cost-bound}
		J(t,x;u^{\varepsilon,v})-J(t,x;\Theta\bar X)
		\ge -c_2\varepsilon^3|x|^2.
	\end{equation}
	Dividing both sides of \eqref{eq:variation-cost-bound} by
	$\varepsilon$ and taking the lower limit as $\varepsilon\downarrow0$,
	we obtain \eqref{eq:equilibrium-condition}.
	This proves part \textup{(ii)} of the theorem.
	
	\medskip
	\noindent Finally, we establish the correspondence between
	solutions of the AIE \eqref{eq:main} and
	time-invariant linear closed-loop equilibrium strategies.
	If $P$ is a solution of \eqref{eq:main}, set $\Theta=\Psi(P)$.
	Then \eqref{eq:main} and \eqref{eq:continuation-matrix} give
	$\Sigma_\Theta(0)=P$.
	By \eqref{eq:feedback}, \eqref{eq:stationary-feedback} holds.
	Hence, by part \textup{(ii)}, $\Theta$ is a time-invariant linear
	closed-loop equilibrium strategy.
	Conversely, if $\Theta$ is a time-invariant linear closed-loop
	equilibrium strategy, then by part \textup{(i)},
	$P:=\Sigma_\Theta(0)$ is finite and positive definite.
	By part \textup{(ii)} and \eqref{eq:feedback}, we have $\Theta=\Psi(P)$.
	Substituting $\Theta=\Psi(P)$ into \eqref{eq:continuation-matrix}
	and setting $r=0$, we see that $P$ is a solution of
	\eqref{eq:main}.
	Thus the two maps are inverses of each other.
\end{proof}

\section{Proof of Proposition~\ref{prop:integrable-counterexample}}\label{app:counterexample}

\begin{proof}
	The characteristic polynomial of $A$ is $z^2+z+1$,
	so its eigenvalues are $(-1\pm i\sqrt3)/2$.
	Moreover, the first leading principal minor of $Q_\kappa$
	and its determinant are both equal to $1$.
	Hence $Q_\kappa>0$.
	Since $h$ is continuous, nonnegative, and tends to zero,
	\[
	L:=\sup_{t\ge0}h(t)<\infty.
	\]
	For any $\varepsilon>0$, integrating $h(t)\le\varepsilon/2$
	for sufficiently large $t$ gives
	$w(t)\ge c_\varepsilon e^{-\varepsilon t/2}$
	for some $c_\varepsilon>0$. Consequently,
	\begin{equation}\label{eq:counter-exponential-divergence}
		\int_0^\infty e^{\varepsilon t}w(t)\,dt=\infty,
		\qquad\varepsilon>0.
	\end{equation}
	
	For the present deterministic system, \eqref{eq:main} becomes
	\begin{equation}\label{eq:counter-fixed-point}
		P
		=
		\int_0^\infty
		w(t)
		e^{(A-BB^T P)^T t}
		\bigl(Q_\kappa+PBB^T P\bigr)
		e^{(A-BB^T P)t}\,dt.
	\end{equation}
	Suppose, for a contradiction, that \eqref{eq:counter-fixed-point}
	has solutions for arbitrarily large $\kappa$.
	For each such solution, write
	$P=\begin{pmatrix}x&y\\y&z\end{pmatrix}\in\mathbb S^2$
	and define
	\begin{equation}\label{eq:counter-ab}
		a:=1-y,
		\qquad
		b:=1+z,
	\end{equation}
	and
	\begin{equation}\label{eq:counter-MS}
		M:=A-BB^T P
		=
		\begin{pmatrix}
			0&-1\\
			a&-b
		\end{pmatrix},
		\qquad
		Q_{\Psi(P)}:=Q_{\kappa}+PBB^T P.
	\end{equation}
	Since $Q_{\Psi(P)}>0$, the integrand in
	\eqref{eq:counter-fixed-point} is positive definite near $t=0$.
	Thus $P>0$, so $z>0$ and $b>1$.
	We also have $a\ge0$.
	Otherwise, $\det M=a<0$, so $M$ has a positive real
	eigenvalue $\mu$ with a real eigenvector $\eta\ne0$.
	We premultiply \eqref{eq:counter-fixed-point} by $\eta^T$ and postmultiply it by $\eta$.
	Using $e^{Mt}\eta=e^{\mu t}\eta$ and \eqref{eq:counter-exponential-divergence}, we obtain
	\[
	\eta^T P\eta
	=
	\eta^T Q_{\Psi(P)}\eta
	\int_0^\infty w(t)e^{2\mu t}\,dt
	=\infty,
	\]
	which is a contradiction.
	Since $b>0$, the polynomial $\zeta^2+b\zeta+a$ is
	a Hurwitz polynomial when $a>0$.
	When $a=0$, $M$ has two distinct eigenvalues $0$ and $-b$.
	Thus $e^{Mt}$ is bounded on $[0,\infty)$ in either case.
	
	Set $Y(t):=e^{M^T t}Q_{\Psi(P)}e^{Mt}$.
	Since $Y$ and $Y'$ are bounded and $w(t)\to0$,
	integration by parts in \eqref{eq:counter-fixed-point} gives
	\begin{equation}\label{eq:counter-H}
		H:=M^T P+PM+Q_{\Psi(P)}
		=\int_0^\infty[-w'(t)]Y(t)\,dt.
	\end{equation}
	Since $\int_0^\infty[-w'(t)]\,dt=1$, $Y(t)>0$, and
	$0\le-w'(t)\le Lw(t)$, we obtain
	\begin{equation}\label{eq:counter-H-order}
		0< H\le LP.
	\end{equation}
	Direct calculation gives
	\[
	H=
	\begin{pmatrix}
		2-a^2&ab+\kappa-x-1\\
		ab+\kappa-x-1&\kappa^2+2a-b^2
	\end{pmatrix}.
	\]
	By the diagonal entries $H_{11},H_{22}$ and
	\eqref{eq:counter-H-order}, we have
	\[
	0\le a<\sqrt2,
	\qquad
	0<\kappa^2+2a-b^2\le L(b-1).
	\]
	Hence
	\[
	\kappa-\frac L2\le b<\sqrt{\kappa^2+2\sqrt2},
	\qquad b=\kappa+O(1).
	\]
	
	We next establish an upper bound for $x$ independent of $\kappa$.
	Write $e^{Mt}e_1=(u(t),v(t))^T$. Then
	\[
	u'=-v,
	\qquad
	v'=au-bv,
	\qquad
	(u(0),v(0))=(1,0).
	\]
	If $a>0$, then
	\[
	\frac{d}{dt}\left(u(t)^2+\frac{v(t)^2}{a}\right)
	=-\frac{2b}{a}v(t)^2\le0,
	\]
	so $|u(t)|\le1$.
	Using this bound, the variation-of-constants formula gives
	\begin{align*}
		v(t)&=a\int_0^t e^{-b(t-s)}u(s)\,ds,\\
		|v(t)|&\le a\int_0^t e^{-b(t-s)}\,ds
		=\frac{a}{b}(1-e^{-bt})\le\frac{a}{b}.
	\end{align*}
	If $a=0$, then $u\equiv1$ and $v\equiv0$,
	so the same estimates hold.
	Since $0\le a<\sqrt2<2$ and $y=1-a$, we have $|y|\le1$.
	Moreover, $0<z=b-1<b$, and $b=\kappa+O(1)$ gives
	$\kappa/b\le2$ for sufficiently large $\kappa$. Hence
	\[
	\begin{aligned}
		(e^{Mt}e_1)^T Q_{\Psi(P)}(e^{Mt}e_1)
		&=(u+\kappa v)^2+v^2+(yu+zv)^2\\
		&\le(1+2a)^2+a^2+(1+a)^2\\
		&<23,
		\qquad t\ge0.
	\end{aligned}
	\]
	From the $(1,1)$ entry of \eqref{eq:counter-fixed-point}
	and the above estimate, we obtain
	\[
	x
	=\int_0^\infty w(t)(e^{Mt}e_1)^T Q_{\Psi(P)}(e^{Mt}e_1)\,dt
	\le 23\int_0^\infty w(t)\,dt=:C_w,
	\]
	where $C_w$ is independent of $\kappa$.
	
	Finally, $a\ge0$ implies
	$H_{12}=ab+\kappa-x-1\ge\kappa-C_w-1$.
	For $\kappa>C_w+1$, the positive definiteness of $H$ gives
	\[
	(\kappa-C_w-1)^2
	\le H_{12}^{\,2}
	<H_{11}H_{22}
	\le2L(b-1)
	=O(\kappa).
	\]
	The left-hand side of the inequality grows quadratically in
	$\kappa$, whereas the right-hand side grows at most linearly,
	which is a contradiction. This completes the proof.
\end{proof}

\section*{Acknowledgments}
Hanxiao Wang is supported in part by the National Natural Science Foundation of China (NSFC) under Grant Nos.~12522121 and~12631016.
At a doctoral seminar he hosted, Professor Jiongmin Yong posed the problem studied in this paper to Wang, who was then a Ph.D. student. Wang is deeply grateful to Professor Yong for the insightful discussions and valuable suggestions that helped shape this work in its early stages.

\ms

\noindent
\textbf{Statement on the use of AI.}
This paper builds on earlier work by Chen, Lou, and Wang~\cite{ChenLouWang2026}.
The main mathematical results were obtained in the summer of 2026, and
Wang subsequently announced this result at several workshops.
The authors wrote most of the manuscript and used AI-assisted tools
only to refine the language, improve the organization, and perform
the calculations in the examples.
These tools played no role in deriving the main mathematical results.

\begingroup
\let\ss\originalss

\endgroup


\begin{thebibliography}{99}
\addtolength{\itemsep}{-1.0ex}

\bibitem{AitRamiZhou2000}
M.~Ait Rami and X.~Y.~Zhou,
\emph{Linear matrix inequalities, Riccati equations, and indefinite stochastic
linear quadratic controls},
IEEE Trans. Automat. Control, 45 (2000), pp. 1131--1143.

\bibitem{BjorkKhapkoMurgoci2017}
T.~Bj\"ork, M.~Khapko, and A.~Murgoci,
\emph{On time-inconsistent stochastic control in continuous time},
Finance Stoch., 21 (2017), pp. 331--360.

\bibitem{CaiChenPengWei2022}
H.~Cai, D.~Chen, Y.~Peng, and W.~Wei,
\emph{On the time-inconsistent deterministic linear-quadratic control},
SIAM J. Control Optim., 60 (2022), pp. 968--991.

\bibitem{ChenLouWang2026}
Y.~Chen, H.~Lou, and H.~Wang,
\emph{Sub-infinite horizon stochastic linear-quadratic optimal control problems
and delayed backward Riccati equations},
arXiv preprint arXiv:2607.08225, 2026.

\bibitem{DouLu2020}
F.~Dou and Q.~L\"u,
\emph{Time-inconsistent linear quadratic optimal control problems for
stochastic evolution equations},
SIAM J. Control Optim., 58 (2020), pp. 485--509.

\bibitem{EkelandLazrak2010}
I.~Ekeland and A.~Lazrak,
\emph{The golden rule when preferences are time inconsistent},
Math. Financ. Econ., 4 (2010), pp. 29--55.

\bibitem{GranasDugundji2003}
A.~Granas and J.~Dugundji,
\emph{Fixed Point Theory},
Springer, New York, 2003.

\bibitem{HuJinZhou2012}
Y.~Hu, H.~Jin, and X.~Y.~Zhou,
\emph{Time-inconsistent stochastic linear-quadratic control},
SIAM J. Control Optim., 50 (2012), pp. 1548--1572.

\bibitem{HuJinZhou2017}
Y.~Hu, H.~Jin, and X.~Y.~Zhou,
\emph{Time-inconsistent stochastic linear-quadratic control: characterization and
uniqueness of equilibrium},
SIAM J. Control Optim., 55 (2017), pp. 1261--1279.

\bibitem{HuangLiYong2015}
J.~Huang, X.~Li, and J.~Yong,
\emph{A linear-quadratic optimal control problem for mean-field stochastic
differential equations in infinite horizon},
Math. Control Relat. Fields, 5 (2015), pp. 97--139.

\bibitem{LiLiPengXu2022}
N.~Li, X.~Li, J.~Peng, and Z.~Xu,
\emph{Stochastic linear quadratic optimal control problem: a reinforcement
learning method},
IEEE Trans. Automat. Control, 67 (2022), pp. 5009--5016.

\bibitem{LiLiWangWu2026}
M.~Li, N.~Li, Y.~Wang, and Z.~Wu,
\emph{Indefinite time-inconsistent stochastic linear-quadratic optimal
control problem with application},
IEEE Trans. Automat. Control, published online, 2026.

\bibitem{Lu2024}
Q.~L\"u,
\emph{Linear quadratic optimal control problems for stochastic evolution
equations in infinite horizon},
Math. Control Relat. Fields, 14 (2024), pp. 1334--1360.

\bibitem{LuMa2024}
Q.~L\"u and B.~Ma,
\emph{Time-inconsistent linear quadratic optimal control problem for
forward-backward stochastic differential equations},
ESAIM Control Optim. Calc. Var., 30 (2024), Art.~76.

\bibitem{LuMaWang2026}
Q.~L\"u, B.~Ma, and H.~Wang,
\emph{Forward-backward stochastic linear-quadratic optimal controls:
equilibrium strategies and non-symmetric Riccati equations},
SIAM J. Control Optim., 64 (2026), pp. 1698--1729.

\bibitem{SchneiderTam2007}
H.~Schneider and B.-S.~Tam,
\emph{Matrices leaving a cone invariant},
in L.~Hogben (ed.), Handbook of Linear Algebra,
Chapman \& Hall/CRC, Boca Raton, 2007, Chapter~26.

\bibitem{Strotz1955}
R.~Strotz,
\emph{Myopia and inconsistency in dynamic utility maximization},
Rev. Econ. Stud., 23 (1955), pp. 165--180.

\bibitem{SunYong2018}
J.~Sun and J.~Yong,
\emph{Stochastic linear quadratic optimal control problems in infinite horizon},
Appl. Math. Optim., 78 (2018), pp. 145--183.

\bibitem{Wang2020}
T.~Wang,
\emph{On closed-loop equilibrium strategies for mean-field stochastic
linear quadratic problems},
ESAIM Control Optim. Calc. Var., 26 (2020), Art.~41.

\bibitem{WeiYu2021}
Q.~Wei and Z.~Yu,
\emph{Infinite horizon forward-backward SDEs and open-loop optimal controls
for stochastic linear-quadratic problems with random coefficients},
SIAM J. Control Optim., 59 (2021), pp. 2594--2623.

\bibitem{YaoZhangZhou2001}
D.~D.~Yao, S.~Zhang, and X.~Y.~Zhou,
\emph{Stochastic linear-quadratic control via semidefinite programming},
SIAM J. Control Optim., 40 (2001), pp. 801--823.

\bibitem{Yong2012}
J.~Yong,
\emph{Time-inconsistent optimal control problems and the equilibrium HJB equation},
Math. Control Relat. Fields, 2 (2012), pp. 271--329.

\bibitem{Yong2017}
J.~Yong,
\emph{Linear-quadratic optimal control problems for mean-field stochastic
differential equations---time-consistent solutions},
Trans. Amer. Math. Soc., 369 (2017), pp. 5467--5523.

\end{thebibliography}
\end{document}